\documentclass{amsart}
\usepackage{amsmath,amsfonts,amssymb,amsthm,mathtools}
\usepackage[margin=1in]{geometry}
\usepackage[hidelinks,pdfusetitle]{hyperref}

\makeatletter
\renewcommand{\subsection}{\@startsection{subsection}{2}{\z@}
  {-3ex plus -1ex minus -.5ex}{1.2ex}{\normalfont\bfseries}}
\renewcommand{\subsubsection}{\@startsection{subsubsection}{3}{\z@}
  {-2ex plus -.5ex minus -.2ex}{.8ex}{\normalfont\bfseries\itshape}}
\makeatother

\newtheorem{lemma}{Lemma}[section]
\newtheorem{proposition}[lemma]{Proposition}
\newtheorem{theorem}[lemma]{Theorem}
\newtheorem{corollary}[lemma]{Corollary}
\theoremstyle{definition}
\newtheorem{definition}[lemma]{Definition}
\newtheorem{conjecture}[lemma]{Conjecture}
\newtheorem{example}[lemma]{Example}
\theoremstyle{remark}
\newtheorem{remark}[lemma]{Remark}
\numberwithin{equation}{section}

\newcommand{\B}{\mathfrak{B}}
\newcommand{\C}{\mathfrak{C}}
\newcommand{\Sch}{\mathfrak{S}}
\newcommand{\id}{\mathrm{id}}
\newcommand{\supp}{\mathrm{supp}}
\newcommand{\wt}{\mathrm{wt}}

\title{Triple Schubert calculus in classical Lie types}
\author{Matthew J. Samuel}
\date{}

\begin{document}
\begin{abstract}
We prove positive triple Pieri formulas for double Schubert polynomials
in types B, C, and D with independent equivariant alphabets.
The first factor is arbitrary; the second is a column class at any
parabolic node in types B and C, or a row class in type D, including
either fork.
At the maximal isotropic node in types B and C, we show that each
off-diagonal coefficient factors into an ordinary Pieri multiplicity
and an explicit positive endpoint weight.
We compute the general coefficients by increasing Bruhat chains in
types B and C and marked subwords in type D.
The positive factors are $y_i$ and $y_i-z_j$ in types B and C,
and $y_a+y_b$ with $a<b$ and $y_i-z_j$ in type D.
We conjecture the same positivity for arbitrary triple products.
\end{abstract}
\maketitle

\section{Introduction}

Pieri rules describe multiplication by special Schubert classes through
explicit combinatorial data. With independent coefficient alphabets,
they must also describe the change of equivariant parameters between
the two factors. This additional information is useful both for
positivity questions and for iterating special-class multiplication.
The signed Weyl groups introduce a further distinction: in types B and C
the positive weights may involve individual coordinate characters,
whereas in type D only sums of two distinct coordinate characters are
needed.

Let $\B_w(x;y)$, $\C_w(x;y)$, and $\mathfrak D_w(x;y)$ denote the stable
double Schubert polynomials of types B, C, and D, in the normalization of
\cite{ikeda2011double}. Here $x$ abbreviates the two common alphabets
$(\xi;\eta)$: the symmetric-function alphabet $\xi$ and the primary
flag alphabet $\eta$. The alphabet $y$ consists of coefficient
parameters. We make this convention explicit in
Section~\ref{sec:ordinary-data}; in particular, $x$ is not a finite
list of Borel roots. For $X\in\{B,C,D\}$, write $W_X$ for the
\emph{stable Weyl group} of type $X$: the union of the finite Weyl groups
$W(X_n)$ under the inclusions that fix the new coordinate. Thus $W_B=W_C$
is the group of signed permutations of finite support, and $W_D$ is its
subgroup of elements with an even number of negative entries.
Writing $\mathsf X$ for the Schubert polynomial family of type $X$, we study
products with independent coefficient alphabets:
\begin{equation}\label{eq:triple-product}
 \mathsf X_u(x;y)\mathsf X_v(x;z)
   =\sum_{w\in W_X} c_{u,v}^{w,\mathsf X}(y;z)\mathsf X_w(x;y),
 \qquad u,v\in W_X.
\end{equation}
The two factors share $(\xi;\eta)$, while $y$ and $z$ are independent.
The coefficients in \eqref{eq:triple-product} are called
\emph{triple Schubert coefficients}. At $z=y$ they are equivariant
Schubert structure constants, and at $y=z=0$ they are ordinary
Schubert structure constants.

In type A, mixed-alphabet Pieri formulas were developed in
\cite{samuelmolev}; general triple positivity was proved by Gao and
Xiong \cite{gao2025grahampositivitytripleschubert}. The quantum and
quantum $K$-theoretic counterparts in
\cite{samuelquantum,samuelquantumk} use positive Pieri transitions as
the elementary steps of multiplication algorithms. The present paper
concerns ordinary cohomology in the other classical Lie types, not a
quantum deformation. Its main problem is to find the appropriate signed
chain data and positive weights. In particular, a type A rule does not
transfer merely by replacing permutations with signed permutations:
the root-length normalization in type B and the two fork nodes in type D
must be treated separately.

For a set $G$ of polynomials, write $\mathbb Z_{\geq 0}[G]$ for the
semiring of finite sums of products of elements of $G$ with nonnegative
integer coefficients.

\begin{conjecture}[Triple positivity in types B and C]\label{conj:triple-bc}
For $X\in\{B,C\}$ and all $u,v,w\in W_X$,
\[
 c_{u,v}^{w,\mathsf X}(y;z)\in
 \mathbb Z_{\geq 0}[y_a : a\geq 1][y_i-z_j : i,j\geq 1].
\]
\end{conjecture}

\begin{conjecture}[Triple positivity in type D]\label{conj:triple-d}
For all $u,v,w\in W_D$,
\[
 c_{u,v}^{w,\mathfrak D}(y;z)\in
 \mathbb Z_{\geq 0}[y_a+y_b : 1\leq a<b][y_i-z_j : i,j\geq 1].
\]
\end{conjecture}

These conjectures concern positivity before the specialization $z=y$.
They should not be confused with Graham positivity
\cite{graham2001positivity}: a mixed difference $y_i-z_j$ can specialize
to either sign of a root. Our formulas prove the stated triple
positivity in the Pieri cases; we do not claim that every displayed
positive expression is termwise Graham-positive after specialization.

\begin{example}[The sign-change reflection]\label{ex:triple-positivity-sharp}
Let $s=[-1]$ in types B and C. Taking $p=1$ and $u=s$ in the diagonal
formulas \eqref{eq:diagonal-C} and \eqref{eq:diagonal-B} gives
\[
 c_{s,s}^{s,\B}(y;z)=y_1,\qquad c_{s,s}^{s,\C}(y;z)=2y_1.
\]
Neither coefficient belongs to the type D semiring: set $y_1=-1$,
$y_i=1$ for $i>1$, and $z_j=-1$ for every $j$. Every $y_a+y_b$ with
$a<b$ and every $y_i-z_j$ is then either $0$ or $2$, whereas the two
coefficients evaluate to $-1$ and $-2$. Since $y_a+y_b$ is a sum of two
type B/C generators, the type D semiring is strictly smaller.
For comparison, the type D fork reflection $f=[-2,-1]$ gives
$c_{f,f}^{f,\mathfrak D}(y;z)=y_1+y_2$ by \eqref{eq:d-diag}.
\end{example}

In types B and C the special signed permutation
\[
 v_p=[-p,1,2,\ldots,p-1,p+1,p+2,\ldots]
\]
indexes the one-row factorial Schur $P$- and $Q$-classes. The ordinary
products by these classes are governed by the chain rules of
Bergeron--Sottile \cite{bergeron2002isotropic}. We show that the same
ordinary chain support controls the triple product with $\mathsf X_{v_p}(x;z)$.
The new contribution of the formula is an explicit positive weight on that
support.

\subsection*{Main results}
The first factor in every Pieri formula below is arbitrary.
\begin{enumerate}
\item \emph{Columns at the maximal isotropic node.}
Theorem~\ref{thm:triple-pieri} expresses each off-diagonal coefficient as
an ordinary Bergeron--Sottile multiplicity times a generating-function
coefficient depending only on the moved and fixed negative values of
the endpoints. Corollary~\ref{cor:explicit-pieri} turns this expression
into a finite positive path sum. The geometric input is
Theorem~\ref{thm:equivariant-incidence}: a torus-invariant cone
calculation determines the equivariant class of the image of the
variety of lines over a Richardson variety.

\item \emph{Columns at all nodes in types B and C.}
Section~\ref{sec:k-row-type-a} identifies the factorial column classes and
gives a type A extraction formula. The increasing incoming-letter rule
of Theorem~\ref{thm:incoming} computes their products directly in the
signed Schubert basis. Its proof, in Section~\ref{sec:elementary-factorization},
factors the elementary multiplication series into ordered Bruhat-edge
operators and uses the left Weyl group action to identify the product.
Section~\ref{sec:general-row-incidence} gives an independent interval
formula and proves integral positivity in type B, where division by
two requires more than positivity in type C.

\item \emph{Type D special classes.}
The spinor row has the interval formula of
Theorem~\ref{thm:d-interval}, with positive factors involving no bare
$y_i$. Section~\ref{sec:d-triple-columns} gives a marked-subword rule
for elementary multiplication and identifies the factorial row
lifts. The resulting triple Pieri rule includes each fork class
separately. The spinor row is also one of these fork rows, so its
ordinary multiplicities can be computed by the deletion rule.

\item \emph{Factorial-function reductions.}
Section~\ref{sec:negative-block-tops} identifies factorial $Q$- and
$P$-functions for a vexillary family of negative-block permutations,
including the longest elements. A determinant expansion and
divided-difference descent provide signed reductions to other classes.
Neither this determinant expansion nor the type A extraction formula
is asserted to be cancellation-free; the general positivity
conjectures remain open.
\end{enumerate}

\section{Conventions and ordinary Pieri data}\label{sec:ordinary-data}

\subsection{Alphabets, normalization, and finite flags}
Let $\Gamma$ and $\Gamma'$ be the integral rings spanned by the Schur
$Q$- and $P$-functions, respectively, indexed by strict partitions.
The stable type C polynomials belong to $\Gamma[\eta,y]$, and the
type B and D polynomials to $\Gamma'[\eta,y]$. The IMN basis theorem
\cite{ikeda2011double} shows that in each case they form a
$\mathbb Z[y]$-basis. Thus \eqref{eq:triple-product} is a unique finite
expansion with coefficients in $\mathbb Z[y,z]$.
We use half the cohomological grading: each coordinate character has
degree one and $\mathsf X_w$ has degree $\ell(w)$. Consequently
\[
 \deg c_{u,v}^{w,\mathsf X}=\ell(u)+\ell(v)-\ell(w)
\]
whenever the coefficient is nonzero. Moreover it vanishes unless
$u\le w$: the product restricts to zero at every fixed point not above
$u$, and triangularity of Schubert restrictions gives the assertion
inductively.

Composition is $(uv)(i)=u(v(i))$, and right multiplication acts on
positions. Trailing fixed entries in one-line notation are usually
omitted. In a section of fixed type, $W_n$ abbreviates $W(X_n)$.
Put $y_{-i}=-y_i$. For $i>0$ the simple reflection $s_i$
exchanges positions $i,i+1$. In types B and C, $s_0$ changes the sign
in position $1$; in type D, $s_0$ exchanges the first two positions
and changes both signs. We use simple roots
\[
 \alpha_i=y_i-y_{i+1}\quad(i>0),\qquad
 \alpha_0=
 \begin{cases}
 -y_1&\text{in type B},\\
 -2y_1&\text{in type C},\\
 -y_1-y_2&\text{in type D}.
 \end{cases}
\]
Thus the restriction of the Schubert divisor $\sigma_{s_i}$ at $s_i$
is $-\alpha_i$. Write $s(w)$ for the number of negative entries.
The B/C normalization is
$\B_w=2^{-s(w)}\C_w$; their Coxeter lengths and Bruhat orders agree.
Type D uses its own length and Bruhat order.

In rank $n$, the primary variables restrict by
$\eta_i|_v=y_{v(i)}$. Our finite Borel variables are instead
\begin{equation}\label{eq:borel-convention}
 X_a=-\eta_{n+1-a},\qquad X_a|_v=-y_{v(n+1-a)}
 \quad(1\le a\le n).
\end{equation}
The rank-$m$ tautological isotropic subbundle has Chern roots
$-X_1,\ldots,-X_m$. The symmetric-function alphabet is specialized by
\[
 \sum_{j\ge0}Q_j(\xi)t^j\bigg|_v
 =\prod_{v(i)<0}\frac{1+y_{|v(i)|}t}{1-y_{|v(i)|}t}.
\]
These conventions distinguish primary flag variables from reversed
Borel roots throughout the paper. Finite-rank calculations take place
after adjoining the scalar parameters $z$. Choosing $n$ to contain the
indices under consideration preserves coefficient extraction at $w$:
$W(X_n)$ is a Bruhat order ideal in the stable group.
We write $\sigma_w$ for a finite-rank Schubert class and $[\sigma_w]$
for extraction of its coefficient.

All generating functions are formal power series at $t=0$.
We set $[t^j]=0$ for $j<0$, interpret an empty product as $1$,
and use $e_0=h_0=1$.

\begin{remark}[Row and column convention]\label{rem:pieri-convention}
We name the Pieri families by their type A specialization in the
primary alphabet $\eta$. Setting the symmetric-function alphabet
$\xi$ and the coefficient alphabet to zero sends a class indexed by
an ordinary permutation to its type A Schubert polynomial. In particular,
\[
 \begin{aligned}
 \Sch_{s_{k-p+1}\cdots s_k}(\eta)
   &=e_p(\eta_1,\ldots,\eta_k) &&(1\le p\le k),\\
 \Sch_{s_{r+p-1}\cdots s_r}(\eta)
   &=h_p(\eta_1,\ldots,\eta_r) &&(r,p\ge1).
 \end{aligned}
\]
Accordingly, we call the B/C families columns and the D families rows.
This is not the strict-partition naming convention: the B/C index
$v_{k,p}$ corresponds to the one-row $k$-strict partition $(p)$, and
at $k=0$ its polynomial is a one-row factorial $Q$- or $P$-function.
The Borel lifts below use the reversed alphabet $X$, not $\eta$.
\end{remark}

\subsection{The labeled \texorpdfstring{$0$}{0}-Bruhat order}

Fix $X\in\{B,C\}$. For $w\in W_X$ we use one-line notation, so $w(i)$
is the signed value in position $i$. Let $\ell(w)$ be its Coxeter length.

We recall the labeled $0$-Bruhat order of
\cite[Sections~1 and~2]{bergeron2002isotropic}. A cover $u\lessdot_0 w$
has $\ell(w)=\ell(u)+1$ and acts on positions by a sign change or by
$(i,j)\mapsto(-j,-i)$ for $0<i<j$. Labels use the \emph{values}
being moved: a sign change of absolute value $\beta$ has one edge,
labeled $\beta$; a pair of absolute values $0<\alpha<\beta$ has two
edges, labeled $\bar\alpha$ and $\beta$. The labeled $0$-Bruhat
\emph{réseau} retains both edges. The labeled $0$-Bruhat \emph{order}
is obtained by deleting the negatively labeled edges.
Labels are ordered as integers, with $\bar a=-a$.
A descent in a label sequence $(a_1,\ldots,a_d)$ is an index $j$
with $a_j>a_{j+1}$; a peak is an interior index $j$ with
$a_{j-1}<a_j>a_{j+1}$.

\begin{definition}
Let $u,w\in W_X$ and $d=\ell(w)-\ell(u)\geq 1$.
For type C, let $N^C_{u,d}(w)$ be the number of length-$d$ saturated
chains from $u$ to $w$ in the labeled $0$-Bruhat réseau with no descents
in their edge-label sequences. For type B, let $N^B_{u,d}(w)$ be the
number of length-$d$ saturated chains in the labeled $0$-Bruhat order
with no peaks.
\end{definition}

The Bergeron--Sottile Pieri theorem says that these are precisely the
ordinary coefficients:
\[
 \C_u(x;0)\C_{v_d}(x;0)
    =\sum_w N^C_{u,d}(w)\C_w(x;0),\qquad
 \B_u(x;0)\B_{v_d}(x;0)
    =\sum_w N^B_{u,d}(w)\B_w(x;0).
\]
In particular, each $N^\mathsf X_{u,d}(w)$ is a nonnegative integer, and
is a power of $2$ when nonzero \cite[Theorems~A and~D]{bergeron2002isotropic}.

For a pair $u,w\in W_X$, define the finite sets
\begin{align}
 M(u,w)&=\{|u(i)|:u(i)\ne w(i)\},\label{eq:moved-set}\\
 F(u,w)&=\{-u(i):u(i)=w(i)<0\}.\label{eq:fixed-negative-set}
\end{align}
Thus $M(u,w)$ records the absolute values moved by $wu^{-1}$, and
$F(u,w)$ records the negative entries fixed in the same position.
For $u\ne w$, set $d=\ell(w)-\ell(u)$ and
$r=|M(u,w)|-d$.

For the special factor $\mathsf X_{v_p}(x;z)$, write
$D_{u,p}^{w,\mathsf X}(y;z)=c_{u,v_p}^{w,\mathsf X}(y;z)$.
The following localization formula is the input for the off-diagonal
part of the positive Pieri rule.

\subsection{Equivariant geometry of the special class}

\begin{theorem}[Equivariant projected-Richardson localization]
\label{thm:equivariant-incidence}
Let $p\geq1$, $u\ne w$, $d=\ell(w)-\ell(u)$, and
$A=M(u,w)\cup F(u,w)$. In type C, if $d\geq1$ and $N^C_{u,d}(w)>0$, then
\begin{equation}\label{eq:equivariant-incidence}
 D_{u,p}^{w,\C}(y;z)
 =2^r\sum_{a\in A}
  \frac{y_a^r
        \prod_{i\in F(u,w)}(y_a+y_i)
        \prod_{j=1}^{p-1}(y_a-z_j)}
       {\prod_{b\in A\setminus\{a\}}(y_a-y_b)}.
\end{equation}
If $d\leq0$, or if $d\geq1$ and $N^C_{u,d}(w)=0$, then
$D_{u,p}^{w,\C}(y;z)=0$.
\end{theorem}

\begin{proof}
Work on the symplectic flag variety in rank $n$ sufficiently large for
the indices and degrees under consideration. Write $S=\mathbb Z[y_1,\ldots,y_n]$,
let $\mathcal N$ be its nil-Hecke ring, and let $\sigma_w$ be the Schubert
class dual to $\partial_w$. We first explain the Cauchy reduction, including
the coefficient action in its tensor product.

\subsubsection{The twisted Cauchy coproduct}
The right $S$-action on the dual and the evaluation of its bimodule tensor
product are
\[
 (f\cdot a)(v)=v(a)f(v),\qquad
 \overline{f\otimes g}(A\otimes B)=f\bigl(A\,g(B)\bigr).
\]
Here $v\in W(C_n)$, $a\in S$, and $A,B\in\mathcal N$; the product
$A\,g(B)$ is in the nil-Hecke ring. In particular, its middle coefficient
cannot be moved past $A$ without applying the nil-Hecke action.
By \cite[Section~3.2 and Proposition~3.4.1]{samuelleibniz},
\[
 \Delta'(\sigma_w)=
 \sum_{\substack{ab=w\\\ell(a)+\ell(b)=\ell(w)}}\sigma_a\otimes_S\sigma_b,
 \qquad
 \sigma_w(vv')=
 \sum_{\substack{ab=w\\\ell(a)+\ell(b)=\ell(w)}}
       \sigma_a(v)\,v\bigl(\sigma_b(v')\bigr).
\]
These are balanced tensors with the displayed right action, not tensors
over a central coefficient ring.

Put $Q_0=1$, $Q_k=\C_{v_k}(x;0)$ for $k\geq1$, and
\[
 \mathcal Q(t)=\sum_{k\geq0}Q_k t^k,\qquad
 a(t)=\prod_{i=1}^n(1+y_i t).
\]
Let $V$ be the tautological Lagrangian subbundle. The Chern-class
description in \cite[Proposition~11.2]{ikeda2011double} gives
\begin{equation}\label{eq:q-cocycle}
 \mathcal Q(t)=\frac{a(t)}{c_t^T(V)},\qquad
 \mathcal Q(t)|_v=\frac{a(t)}{v(a(t))}.
\end{equation}
Consequently
\[
 \mathcal Q(t)|_{vv'}=
       \mathcal Q(t)|_v\,v\bigl(\mathcal Q(t)|_{v'}\bigr),
\]
so $\mathcal Q(t)$ is group-like for the twisted coproduct, in the
$t$-adic completion.
If
\[
 \sigma_u\mathcal Q(t)=\sum_w H_u^w(t)\sigma_w,
\]
the dual nil-Hecke description is the exact identity
\begin{equation}\label{eq:q-conjugation}
 H_u^w(t)=\sigma_u\bigl(a(t)\partial_w a(t)^{-1}\bigr).
\end{equation}
Indeed, on a Weyl-group element $v$, conjugation by $a(t)$ gives
$a(t)v a(t)^{-1}=(a(t)/v(a(t)))v$; apply $\sigma_u$ and extend linearly
over the fraction field of $S$. This is the multiplication encoded by the
Leibniz coproduct \cite[Proposition~3.5.1]{samuelleibniz}.
For example, with simple roots $-2y_1,y_1-y_2,\ldots,y_{n-1}-y_n$ and
$\partial_i=(1-s_i)/\alpha_i$, one gets
\[
 a(t)\partial_0a(t)^{-1}
   =\frac{1+y_1t}{1-y_1t}\partial_0+\frac{t}{1-y_1t},
 \qquad
 a(t)\partial_i a(t)^{-1}=\partial_i\quad(i>0).
\]
The second term in the first identity is precisely a middle-coefficient
contribution.

Adjoin the independent $z_j$ as scalar parameters fixed by the Weyl action.
For the factorial special class, the same Chern-class description gives
\begin{equation}\label{eq:row-alphabet-transfer}
 \C_{v_p}(x;z)=[t^p]\,\mathcal Q(t)\prod_{j=1}^{p-1}(1-z_jt),
 \qquad
 D_{u,p}^{w,\C}(y;z)=[t^p]\,H_u^w(t)\prod_{j=1}^{p-1}(1-z_jt).
\end{equation}
Thus the new alphabet is separated without assuming an equivariant
Pieri rule. It remains to evaluate $H_u^w(t)$.

\subsubsection{The equivariant cycle calculation}
Opposite Schubert classes and Schubert cycles are dual under equivariant
integration. Hence
\[
 H_u^w(t)=\int_R^T\mathcal Q(t),\qquad R=X^u\cap X_w.
\]
This is zero unless $u\leq w$. Since $u\ne w$, we may assume $u<w$;
then $R$ is irreducible of dimension $d>0$.
Set $S(v)=\{i:v^{-1}(i)<0\}$ and
\[
 I=\bigcap_{v\in[u,w]}S(v),\qquad
 J=\biggl(\bigcup_{v\in[u,w]}S(v)\biggr)\setminus I,\qquad m=|J|.
\]
Consider the line-forgetting map
$q:\mathbb P(V|_R)\longrightarrow\mathbb P(\mathbb C^{2n})$ and its
image $Y$. Its coordinate span is $\mathbb P(K)$, where $K$ has weight
$-y_i$ for $i\in I$, both weights $\pm y_i$ for $i\in J$, and weight
$y_i$ otherwise. To justify this description, each of the weights
$\pm y_i$ is a vertex of their convex hull. If its coordinate occurs on
$Y$, a one-parameter subgroup limit gives the corresponding coordinate
line in $Y$. The projective fiber over this line has a torus fixed point,
so that line occurs in $V|_v$ for some $v\in[u,w]$. The converse is immediate.

If $q$ drops dimension, its cycle pushforward is zero, and the projective
bundle formula gives $H_u^w(t)=0$. Otherwise let $e$ be its generic degree
and put $h=\operatorname{codim}_{\mathbb P(K)}Y=m-d$. We claim that
\begin{equation}\label{eq:paired-cone}
 [Y]_T=b(2H)^h,\qquad b\in\mathbb Z_{>0},\quad
 H=c_1^T(\mathcal O_{\mathbb P(K)}(1)).
\end{equation}
For $i\in J$, write $U_i=X_iX_{-i}$ for the product of opposite
coordinates. A homogeneous torus weight vector in the coordinate ring of
$K$ is a monomial times a homogeneous polynomial in the $U_i$:
its weight fixes the difference of the exponents in each opposite pair
and the exponent of each unpaired coordinate. The homogeneous prime ideal
of the cone over $Y$ contains no coordinate, by the definition of its
span. Cancelling those monomials shows that this ideal is extended from a
homogeneous prime ideal in $\mathbb C[U_i:i\in J]$.

The pair-product map is flat: $\mathbb C[X_i,X_{-i}]$ is free over
$\mathbb C[U_i]$, with basis $1$ and the positive powers of either
coordinate. Tensor these free modules and adjoin the unpaired variables.
Degenerate the ideal in the $U_i$ to a monomial initial ideal. Its top
cycle is a sum of codimension-$h$ coordinate spaces of total multiplicity
$b>0$. Flat pullback preserves this cycle calculation. Each such space
pulls back to $h$ invariant quadratic equations $X_iX_{-i}=0$, each of
equivariant class $2H$. This proves \eqref{eq:paired-cone}.

The projective bundle formula, first on $\mathbb P(V|_R)$ and then on
$\mathbb P(K)$, now gives
\[
 \int_R^T[t^k]\frac{1}{c_t^T(V)}
   =e b\,2^h[t^{k-d}]\frac{1}{c_t^T(K)}.
\]
Consequently
\begin{equation}\label{eq:bc-interval-series}
 H_u^w(t)=e b\,2^h t^d
       \frac{\prod_{i\in I}(1+y_it)}
            {\prod_{i\in I}(1-y_it)\prod_{i\in J}(1-y_it)}.
\end{equation}
At degree $d$, forgetting equivariance identifies $e b\,2^h$ with
$N^C_{u,d}(w)$. In the dimension-dropping case the latter is zero.
Conversely it cannot be zero in the generically finite case, since
$e,b>0$. This proves vanishing in all degrees whenever the ordinary
degree-$d$ Pieri coefficient is zero.

\subsubsection{From interval data to endpoint data}
Suppose $N^C_{u,d}(w)>0$. The ordinary Pieri rule gives $u\leq_0 w$.
For such endpoints, the coordinate insertion of
\cite[Lemma~4.6]{bergeron2002isotropic} shows that a position with
$u(j)=w(j)$ is fixed throughout the Richardson variety. For the chosen
opposite coordinate flags these insertions are $T$-equivariant; no
translation by a general group element is used. Thus a fixed
negative value contributes to $I$, and a fixed positive value contributes
to neither $I$ nor $J$.
On the other hand, choose a saturated $0$-Bruhat chain from $u$ to $w$.
Every absolute value in $M(u,w)$ moves on that chain. Each $0$-Bruhat
cover reverses the sign of every value it moves, so each such absolute
value occurs with both signs at fixed points in $[u,w]$. It follows that
\[
 I=F(u,w),\qquad J=M(u,w).
\]
Now \eqref{eq:bc-interval-series} and
\eqref{eq:row-alphabet-transfer} give
\[
 D_{u,p}^{w,\C}(y;z)
 =N^C_{u,d}(w)[t^{p-d}]
 \frac{\prod_{i\in F(u,w)}(1+y_it)\prod_{j=1}^{p-1}(1-z_jt)}
      {\prod_{i\in M(u,w)\cup F(u,w)}(1-y_it)}.
\]
The ordinary Bergeron--Sottile rule gives
$N^C_{u,d}(w)=2^{|M(u,w)|-d}=2^r$. The standard divided-difference
identity, applied at the nodes $(y_a)_{a\in A}$ to
$T^r\prod_{i\in F(u,w)}(T+y_i)\prod_{j=1}^{p-1}(T-z_j)$, converts the
last display into \eqref{eq:equivariant-incidence}.
\end{proof}

\section{The positive triple Pieri formula}\label{sec:maximal-pieri}

\begin{theorem}[Positive triple Pieri formula]
\label{thm:triple-pieri}
Let $X\in\{B,C\}$, $p\geq1$, and $u,w\in W_X$. Define
$D_{u,p}^{w,\mathsf X}(y;z)$ by
\[
 \mathsf X_u(x;y)\mathsf X_{v_p}(x;z)
   =\sum_w D_{u,p}^{w,\mathsf X}(y;z)\mathsf X_w(x;y).
\]
If $w=u$, put $F=F(u,u)$. Then
\begin{align}
 D_{u,p}^{u,\C}(y;z)
 &= [t^p]\,
 \frac{\prod_{i\in F}(1+y_i t)}
      {\prod_{i\in F}(1-y_i t)}
 \prod_{j=1}^{p-1}(1-z_jt),\label{eq:diagonal-C}\\
 D_{u,p}^{u,\B}(y;z)
 &= \frac12[t^p]\,
 \frac{\prod_{i\in F}(1+y_i t)}
      {\prod_{i\in F}(1-y_i t)}
 \prod_{j=1}^{p-1}(1-z_jt).\label{eq:diagonal-B}
\end{align}

Suppose $w\ne u$. If $d=\ell(w)-\ell(u)$ satisfies $1\leq d\leq p$
and $N^\mathsf X_{u,d}(w)>0$, then
\begin{equation}\label{eq:offdiagonal-formula}
 D_{u,p}^{w,\mathsf X}(y;z)
 =N^\mathsf X_{u,d}(w)\,[t^{p-d}]\,
 \frac{\prod_{i\in F(u,w)}(1+y_i t)
       \prod_{j=1}^{p-1}(1-z_jt)}
      {\prod_{i\in M(u,w)\cup F(u,w)}(1-y_i t)}.
\end{equation}
In all other cases, $D_{u,p}^{w,\mathsf X}(y;z)=0$.

As polynomials in independent alphabets, the off-diagonal coefficients
have support exactly the union, over $1\leq d\leq p$, of the ordinary
Bergeron--Sottile Pieri supports for multiplication by the columns $v_d$.
Specializing the alphabets can shrink this support.
Every coefficient in \eqref{eq:diagonal-C}--\eqref{eq:offdiagonal-formula}
is a nonnegative integer combination of products of factors of the forms
\[
 y_i,\qquad y_i+y_j,\qquad y_i-z_j.
\]
\end{theorem}

\begin{proof}
We first treat type C. If $u=w$, the coefficient is the restriction of
the special class to the fixed point $u$. By the factorial $Q$-function
Chern-class formula
\cite[Proposition~11.2]{ikeda2011double}, the restriction is
\[
 D_{u,p}^{u,\C}(y;z)
 =[t^p]\,
 \frac{\prod_{i\in F(u,u)}(1+y_it)}
      {\prod_{i\in F(u,u)}(1-y_it)}
 \prod_{j=1}^{p-1}(1-z_jt),
\]
which is \eqref{eq:diagonal-C}. The type B identity follows from the normalization
$\B_w=2^{-s(w)}\C_w$ and $\B_{v_p}=2^{-1}\C_{v_p}$, where $s(w)$ is the
number of negative entries of $w$; equivalently, the type B special class
is the factorial $P$-class.

Now suppose $u\ne w$. If the ordinary type C Pieri coefficient is nonzero,
Theorem~\ref{thm:equivariant-incidence} gives
\eqref{eq:equivariant-incidence}.
By the Bergeron--Sottile formula,
$N^C_{u,d}(w)=2^r$: their exponent is the number of irreducible type-A
factors of $wu^{-1}$, and minimality identifies that number with
$|M(u,w)|-d=r$. The sum in
\eqref{eq:equivariant-incidence} is the divided difference, at the nodes
$y_a$ for $a\in A$, of
\[
 f(T)=T^r\prod_{i\in F(u,w)}(T+y_i)
             \prod_{j=1}^{p-1}(T-z_j).
\]
The divided-difference identity
\[
 [y_{a_1},\ldots,y_{a_m}]f(T)
 =[t^{\deg f-m+1}]
   \frac{\prod_\nu(1+b_\nu t)}
        {\prod_{a\in A}(1-y_at)}
\quad\text{if }f(T)=\prod_\nu(T+b_\nu)
\]
with coefficient indices below zero interpreted as zero,
therefore turns \eqref{eq:equivariant-incidence} into
\eqref{eq:offdiagonal-formula}. Indeed,
$\deg f-|A|+1=p-d$.

Vanishing outside the ordinary supports follows from
Theorem~\ref{thm:equivariant-incidence}; on a supported endpoint with
$d\leq p$, the monomial $z_1\cdots z_{p-d}$ has nonzero coefficient in
\eqref{eq:offdiagonal-formula}. For type B, the relation
$\B_w=2^{-s(w)}\C_w$ gives
\[
 D_{u,p}^{w,\B}
 =2^{s(w)-s(u)-1}D_{u,p}^{w,\C},\qquad
 N^B_{u,d}(w)=2^{s(w)-s(u)-1}N^C_{u,d}(w),
\]
so the same polynomial factor occurs, with the type B ordinary
multiplicity. This proves \eqref{eq:offdiagonal-formula} in both types.

It remains to prove positivity. We use a standard path expansion of
divided differences. For an ordered list of nodes $x_1,\ldots,x_m$ and
$f(T)=\prod_{\nu=1}^L(T+b_\nu)$, one has
\[
 [x_1,\ldots,x_m]f(T)
 =[t^{L-m+1}]
   \frac{\prod_{\nu=1}^L(1+b_\nu t)}
        {\prod_{k=1}^m(1-x_kt)}
 =\sum_{\gamma}\wt(\gamma).
\]
The sum is over paths that start at node $1$, end at node $m$, and,
for each factor $T+b_\nu$, either stay at node $k$ with weight $x_k+b_\nu$
or advance from $k$ to $k+1$ with weight $1$. The identity follows by applying successively
$[x_1,\ldots,x_j](Tg)=x_j[x_1,\ldots,x_j]g+
[x_1,\ldots,x_{j-1}]g$, starting with the constant polynomial $1$.
For $j=1$ the second term is omitted.
The nodes are formal variables, not numerically ordered quantities.
The path sum is polynomial, so the identity also extends to
specializations with coincident nodes.

For \eqref{eq:offdiagonal-formula}, take the nodes
$x_k=y_{a_k}$ for the increasing list $a_1<\cdots<a_m$ of $A$ and the
factors
\[
 \underbrace{T,\ldots,T}_{r\text{ factors}},\qquad
 (T+y_i)\ (i\in F(u,w)),\qquad
 (T-z_j)\ (1\leq j<p).
\]
Every path weight is therefore a product of factors $y_i$, $y_i+y_j$,
and $y_i-z_j$, and the scalar multiplicity
$N^\mathsf X_{u,d}(w)$ is a positive integer.

For the diagonal terms, list $F(u,u)=\{f_1<\cdots<f_s\}$. The identity
\[
 \prod_{q=1}^s\frac{1+y_{f_q}t}{1-y_{f_q}t}-1
 =2t\sum_{q=1}^s y_{f_q}
   \frac{\prod_{i<q}(1+y_{f_i}t)}
        {\prod_{i\leq q}(1-y_{f_i}t)}
\]
shows that the type C diagonal coefficient is a sum of positive path
weights with one distinguished factor $2y_{f_q}$. For each $q$, the
remaining coefficient is the divided difference at
$y_{f_1},\ldots,y_{f_q}$ of
\[
 \prod_{i<q}(T+y_{f_i})\prod_{j=1}^{p-1}(T-z_j),
\]
in degree $p-1$. Type B is half this expression, so its distinguished
factor is $y_{f_q}$. The path expansion gives the remaining factors as
$y_i+y_j$ and $y_i-z_j$. This proves positivity and completes the proof.
\end{proof}

\subsection{Finite sums for the individual coefficients}
For a list of nodes $x=(x_1,\ldots,x_m)$ with $m\geq1$ and a list
$b=(b_1,\ldots,b_{m+k-1})$, define
\begin{equation}\label{eq:explicit-weight}
 W_k(x;b)=
 \sum_{1\leq i_1\leq\cdots\leq i_k\leq m}
       \prod_{j=1}^k (x_{i_j}+b_{i_j+j-1}),\qquad W_0(x;b)=1 .
\end{equation}
Thus $W_k$ is a finite sum of products of exactly $k$ linear factors.
We also set $W_k=0$ for $k<0$. Whenever an empty node list occurs below,
its contribution is zero; in those instances the corresponding numerator
has degree strictly smaller than the coefficient index.

\begin{corollary}[Positive formula for a fixed endpoint]\label{cor:explicit-pieri}
Let $p\geq1$ and $w\ne u$.
The coefficient is zero unless $1\leq d=\ell(w)-\ell(u)\leq p$ and
$N^\mathsf X_{u,d}(w)>0$. Otherwise list $M(u,w)\cup F(u,w)$ as
$a_1<\cdots<a_m$ and $F(u,w)$ as $f_1<\cdots<f_s$. With $r=|M(u,w)|-d$,
\begin{equation}\label{eq:explicit-offdiagonal}
 D_{u,p}^{w,\mathsf X}(y;z)
 =N^\mathsf X_{u,d}(w)\,
 W_{p-d}\bigl((y_{a_1},\ldots,y_{a_m});
   (\underbrace{0,\ldots,0}_{r},y_{f_1},\ldots,y_{f_s},-z_1,\ldots,-z_{p-1})\bigr).
\end{equation}
In particular, when $d=p$ the only summand is the empty product.

For $w=u$, instead list $F(u,u)$ as $f_1<\cdots<f_s$. The diagonal
coefficient is
\begin{equation}\label{eq:explicit-diagonal}
 D_{u,p}^{u,\mathsf X}(y;z)=
 \kappa_\mathsf X\sum_{q=1}^s y_{f_q}\,
 W_{p-1}\bigl((y_{f_1},\ldots,y_{f_q});
       (y_{f_1},\ldots,y_{f_{q-1}},-z_1,\ldots,-z_{p-1})\bigr),
 \qquad \kappa_\B=1,\quad \kappa_\C=2 .
\end{equation}
The sum is zero for $s=0$.
\end{corollary}
\begin{proof}
In the path expansion of Theorem~\ref{thm:triple-pieri}, record the node
$i_j$ of the $j$th stay. Before that stay the path has made $i_j-1$
advances and $j-1$ stays, so its factor is $x_{i_j}+b_{i_j+j-1}$.
Conversely, the weakly increasing list of stay nodes determines the
whole path: advance to each indicated node, stay there, and after the
last stay advance to $m$. This gives \eqref{eq:explicit-weight}.
For the off-diagonal path there are $p-d$ stays. For the $q$th term of
the diagonal telescoping sum there are $p-1$ stays in addition to the
distinguished factor $\kappa_\mathsf X y_{f_q}$.
\end{proof}

\subsection{Examples and specializations}

\begin{example}[A complete product]\label{ex:complete-product}
Let $s=[-1]$. The product by the column $v_2=[-2,1]$ is
\[
 \begin{aligned}
 \C_s(x;y)\C_{v_2}(x;z)
 ={}&2\C_{v_3}(x;y)+\C_{[-2,-1]}(x;y)\\
 &+2\bigl(y_1+(y_2-z_1)\bigr)\C_{v_2}(x;y)
   +2y_1(y_1-z_1)\C_s(x;y),\\
 \B_s(x;y)\B_{v_2}(x;z)
 ={}&\B_{v_3}(x;y)+\B_{[-2,-1]}(x;y)\\
 &+\bigl(y_1+(y_2-z_1)\bigr)\B_{v_2}(x;y)
   +y_1(y_1-z_1)\B_s(x;y).
 \end{aligned}
\]
The ordinary degree-two Pieri multiplicities are $2,1$ in type C and $1,1$
in type B; the lower-length terms are the mixed-alphabet corrections.
At $z=y$ the diagonal term disappears, whereas the coefficient at
$v_2$ becomes $2y_2$ or $y_2$. At $y=z=0$ only the two
length-three endpoints remain. Thus the support statement in
Theorem~\ref{thm:triple-pieri} is a statement about independent
alphabets, not every specialization.
\end{example}

\begin{example}[Two stay positions]\label{ex:two-stays}
Take $u=[1,-2]$, $w=[-1,-2]$, and $p=3$. The single sign-change cover
has multiplicity one in both types. Here $M=\{1\}$, $F=\{2\}$, and $d=1$.
The stay nodes in \eqref{eq:explicit-offdiagonal} are $(1,1)$, $(1,2)$,
or $(2,2)$, so the coefficient is
\[
 D_{u,3}^{w,\mathsf X}(y;z)=
 (y_1+y_2)(y_1-z_1)+(y_1+y_2)(y_2-z_2)+(y_2-z_1)(y_2-z_2).
\]
\end{example}

\begin{example}[A diagonal coefficient]
In type C, let $u=[-1]$ and $p=3$. The diagonal coefficient is
\[
 D_{[-1],3}^{[-1],\C}(y;z)
   =2y_1(y_1-z_1)(y_1-z_2),
\]
whereas in type B it is
$D_{[-1],3}^{[-1],\B}(y;z)=y_1(y_1-z_1)(y_1-z_2)$.
The factors are the diagonal restrictions; no ordinary off-diagonal
chain is involved.
\end{example}

\begin{corollary}[Monomial coefficients and specializations]
In types B and C, setting $z=y$ in \eqref{eq:triple-product} gives the
equivariant Schubert structure constants. For the column factor $v=v_p$,
setting $y=z=0$ recovers the ordinary Bergeron--Sottile Pieri rule.

For a diagonal or supported off-diagonal endpoint as in
Corollary~\ref{cor:explicit-pieri}, put $A=M(u,w)\cup F(u,w)$,
$F=F(u,w)$, and $d=\ell(w)-\ell(u)$. Set $K=N^\mathsf X_{u,d}(w)$
off the diagonal and $K=\kappa_\mathsf X/2$ on the diagonal.
For a nonnegative exponent vector $\alpha$ supported on $A$ and a subset
$J\subseteq\{1,\ldots,p-1\}$ with $|\alpha|+|J|=p-d$, the coefficient of
$y^\alpha\prod_{j\in J}z_j$ in $D_{u,p}^{w,\mathsf X}(y;z)$ is
\[
 (-1)^{|J|} K\,2^{|\{i\in F:\alpha_i>0\}|}.
\]
All other monomials have coefficient zero.
\end{corollary}
\begin{proof}
For the specializations, set $z=y$ in the product and then set $y=0$.
For the monomial assertion, choosing $-z_jt$ precisely for $j\in J$
contributes $(-1)^{|J|}$. For $i\in F$, the series
$(1+y_it)/(1-y_it)=1+2\sum_{h\geq1}(y_it)^h$ supplies a factor of $2$
exactly when $\alpha_i>0$; for $i\in A\setminus F$ every power has
coefficient one. The total degree selects the indicated monomials.
In type B on the diagonal, $|J|<p$ forces at least one positive
$\alpha_i$ in $F$, so the result is integral despite $K=1/2$.
\end{proof}

\section{General \texorpdfstring{$k$}{k}-column products}\label{sec:k-row-type-a}

\subsection{Factorial lifts and type A extraction}
Fix $0\le k<n$, set $m=n-k$, $l=n+k$, and let $v_{k,p}$ be the
$k$-Grassmannian element for the one-row $k$-strict partition $(p)$,
$1\le p\le l$. This is a column in the convention of
Remark~\ref{rem:pieri-convention}.
Explicitly, for $p\le k$ it is $s_{k-p+1}\cdots s_k$. For $p>k$,
put $a=p-k$ and list $\{1,\ldots,n\}\setminus\{a\}$ as
$b_1<\cdots<b_{n-1}$; then
\[
 v_{k,p}=[b_1,\ldots,b_k,-a,b_{k+1},\ldots,b_{n-1}].
\]
The first factor need not be $k$-Grassmannian. Use the Borel variables
of \eqref{eq:borel-convention}, and put
\[
 U=(X_1,\ldots,X_n,-X_n,\ldots,-X_1),\qquad
 T=(-y_n,\ldots,-y_1,z_1,\ldots,z_n).
\]
Thus $U$ is the list of roots obtained by restricting the ambient type A
flag to the symplectic flag. Write $E_j$ for the restriction of the
type A factorial elementary Schubert polynomial
\[
 E_{j,l}(U;T)=[t^j]\,
 \frac{\prod_{a=1}^l(1+U_a t)}{\prod_{a=1}^{l-j+1}(1+T_a t)} .
\]

\begin{proposition}[Reduction of the column]\label{prop:k-row-columns}
In the finite type C Borel presentation with left parameters $y$, the
image $R_{k,p}$ of $\C_{v_{k,p}}(x;z)$ is as follows:
\[
 R_{k,p}=
 \begin{cases}
 E_p,&p\le k+1,\\[2pt]
 \displaystyle\sum_{b=0}^{d} c_{d,b}\,E_{k+1+b},&d=p-k-1>0 .
 \end{cases}
\]
Set $c_{0,0}=1$, with entries outside $0\le b\le i$ in row $i$ zero.
For $1\le i\le d$ the transfer weights are
\[
 c_{i,b}=c_{i-1,b-1}+(y_{b+1}-z_i)c_{i-1,b}.
\]
In particular all transfer weights are positive expressions in the mixed
differences. At $y=z=0$ the column is represented by
$h_p(X_1,\ldots,X_m)=e_p(U_1,\ldots,U_l)$ in the Borel quotient.
\end{proposition}
\begin{proof}
Put $r=k+1-p$, and let $H_r(t)$ be $\prod_{i=1}^{r}(1+z_i t)^{-1}$
for $r\ge0$, and $\prod_{i=1}^{-r}(1-z_i t)$ for $r<0$.
The one-row case of the double theta formula \cite{tamvakiswilson2016theta}
is the degree-$p$ coefficient of the single theta series times $H_r(t)$.
The single series is the product of the Schur $Q$-series and the
elementary series in the first $k$ primary variables. By IMN
localization \cite{ikeda2011double} its value at $v$ is
\[
 \prod_{v(i)<0}\frac{1+y_{|v(i)|}t}{1-y_{|v(i)|}t}
 \prod_{i=1}^k(1+y_{v(i)}t)
 =\frac{\prod_{i=1}^n(1+y_i t)}{\prod_{a=1}^m(1-X_a t)} .
\]
Equivariant fixed-point restriction is injective. The Borel relation
$\prod_{a=1}^n(1-X_a^2t^2)=\prod_{i=1}^n(1-y_i^2t^2)$
therefore gives two expressions for the column:
\begin{equation}\label{eq:k-row-two-lifts}
 R_{k,p}=[t^p]\frac{\prod_{i=1}^n(1+y_i t)H_r(t)}
                          {\prod_{a=1}^m(1-X_a t)}
        =[t^p]\frac{\prod_{a=1}^{l}(1+U_a t)H_r(t)}
                          {\prod_{i=1}^n(1-y_i t)} .
\end{equation}
If $r\ge0$, the second expression is exactly $E_p$. If $r=-d<0$,
expand $\prod_{i=1}^d(S-z_i)$ in the Newton basis
$\prod_{i=1}^b(S-y_i)$. Multiplication by $S-z_i$ gives the displayed
recursion. Substituting $S=1/t$ and multiplying by $t^d$ gives
\[
 H_{-d}(t)=\sum_{b=0}^d c_{d,b}t^{d-b}\prod_{i=1}^b(1-y_i t).
\]
The last product cancels $b$ denominator factors in
\eqref{eq:k-row-two-lifts}, leaving precisely $E_{k+1+b}$.
Alternatively, for $p\ge k+1$ the first expression in
\eqref{eq:k-row-two-lifts} is a single type A factorial \emph{complete}
symmetric polynomial in $X_1,\ldots,X_m$ with parameters $T$: its numerator is
$\prod_{i=1}^{m+p-1}(1-T_i t)$.
\end{proof}

\begin{corollary}[Type A extraction]\label{cor:k-row-type-a}
Fix $u,w\in W_n$. Let $\gamma_{p,j}$ be the coefficient of $E_j$ in
Proposition~\ref{prop:k-row-columns}.
Choose a polynomial lift $P_u(X;y)$ of the left type C class. In independent
variables $V$, expand
\[
 P_u(V_1,\ldots,V_n;y)=\sum_a L_{u,a}(y)\Sch_a(V).
\]
Let $P_{a,j}^{b,A}(0;T)$ be the coefficient of $\Sch_b(V)$ in
$\Sch_a(V)E_{j,l}(V;T)$, given by the type A triple Pieri rule
\cite[Theorem~7.1]{samuelmolev}. Then
\[
 c_{u,v_{k,p}}^{w,\C}(y;z)=
 \sum_{a,j,b} L_{u,a}(y)\,\gamma_{p,j}\,P_{a,j}^{b,A}(0;T)\,
 \left.(\partial_w^C\Sch_b(U))\right|_{X_a=-y_{n+1-a}} .
\]
Use stable type A polynomials for the intermediate product (all use at
most $l$ variables). In type B multiply the answer by
$2^{s(w)-s(u)-\mathbf1_{p>k}}$, where $s(v)$ counts negative entries.
\end{corollary}
\begin{proof}
Here $\partial_i^C$ for $i>0$ is $(1-s_i)/(X_{n-i}-X_{n+1-i})$,
with $s_i$ swapping these variables, and $\partial_0^C$ is
$(1-s_0)/(2X_n)$ with $s_0$ negating $X_n$. For a reduced word of $w$
apply its operators from right to left. By Schubert divided-difference
recursion followed by restriction at the identity, this functional is
$1$ on $\C_w(x;y)$ and $0$ on every other basis element: a surviving
nonidentity class restricts to zero there. Apply the functional after
multiplying the polynomials in type A and substituting $V=U$.
The result is independent of the lift. For an explicit lift start at
$w_0$ with
\[
 P_{w_0}=\prod_{a=1}^n\ \prod_{\lambda\in
 \{\pm y_1,\ldots,\pm y_{n+1-a}\}\setminus\{y_{n+1-a}\}}(X_a-\lambda)
\]
and apply divided differences along right descents to $u$. This top
polynomial vanishes off $w_0$ (use the first differing flag position) and
has the point Euler class at $w_0$. Finally use the IMN type B normalization;
the index $v_{k,p}$ has one negative entry exactly when $p>k$.
\end{proof}

\begin{example}
For $n=3$, $k=1$, $u=[-1,2,3]$ and $w=[1,-2,3]$, the ordinary input
has lift $\Sch_{1243}(X)$. At $p=2$ ordinary type A Pieri gives
\[
 \Sch_{1243}\,h_2(X_1,X_2)=\Sch_{1432}+\Sch_{15234}.
\]
Both summands extract to $1$ at $w$, so $N^{C,1}_{u,2}(w)=2$ and
$N^{B,1}_{u,2}(w)=1$. At $p=3$, the column reduction is
$E_3+(y_1-z_1)E_2$; extraction gives $2y_2+2(y_1-z_1)$ in type C.
The reduction is not in general a positive signed-permutation rule:
for instance the ordinary top-polynomial lift specified above for
$[-2,-1,3]$ is $s_{21}(X_1,X_2,X_3)-s_{111}(X_1,X_2,X_3)$.
Thus even with positive transfer weights, the change to type A can
introduce subtraction.
\end{example}

\subsection{An increasing incoming-letter rule}\label{sec:incoming-letters}

There is a rule that uses neither a polynomial lift nor
subtraction. Work in $W_n$ with $0\le k<n$ and the ordinary integer order
$-n<\cdots<-1<1<\cdots<n$. At a vertex $v$ put
\[
 A_k(v)=\{-v(i):k<i\le n\}.
\]
For each full Bruhat cover $v\lessdot v'$ draw one edge for each
$b\in A_k(v')\setminus A_k(v)$, labeled $b$. Draw no edge if this
difference is empty. A chain may use either of two parallel edges but
takes only one label at each cover. Retain the chains with
\emph{strictly increasing} labels. At $k=0$ the edge labels are those
of the Bergeron--Sottile symplectic r\'eseau; at general $k$ one keeps
only the letters that actually enter the signed suffix.
Write $\Gamma_k^\uparrow(u,w)$ for this set of labeled chains,
including the empty chain when $u=w$.

To decorate such a chain $\gamma$ from $u$ to $w$, scan the $2n$ letters
in order, starting at $u$. At each letter $b$, first take the edge of
$\gamma$ labeled $b$, if there is one. Record $b$ if it belongs to
$A_k$ of the \emph{current} vertex. Write $D_\gamma$ for the set recorded,
$P=\{i>0:i\in D_\gamma\}$ and $F=\{1\le i\le n:-i\notin D_\gamma\}$.
Set $d=\ell(w)-\ell(u)$, $q=p-d$, $r=k+1-p$, and $y_{-i}=-y_i$.

\begin{theorem}[Incoming-letter Pieri rule]\label{thm:incoming}
The coefficient $c^{w,\C}_{u,v_{k,p}}(y;z)$ is the sum over these chains
of the following individual weights, taken to be zero for $q<0$:
\begin{equation}\label{eq:incoming-weight}
 [t^q]\frac{\prod_{i\in F}(1+y_it)}{\prod_{i\in P}(1-y_it)}H_r(t),
\end{equation}
where $H_r$ is as in \eqref{eq:k-row-two-lifts}. In particular the
ordinary degree-$p$ multiplicity is the number of increasing
chains of length $p$.
The proof is given in Section~\ref{sec:elementary-proof}.
\end{theorem}

\begin{lemma}[Positivity of each weight]\label{lem:incoming-weight}
One has $|D_\gamma|=n-k+d$. For $q\ge0$, take the following lists
in \eqref{eq:explicit-weight}:
\[
 x=(y_P,-z_1,\ldots,-z_{\max(r,0)}),\qquad
 b=(y_F,-z_1,\ldots,-z_{\max(-r,0)})
\]
(an index range of length zero is omitted). The weight in
\eqref{eq:incoming-weight} is $W_q(x;b)$. It is a nonnegative integral
sum of products of $y_i+y_j$ and $y_i-z_j$. An empty node list contributes
zero.
\end{lemma}
\begin{proof}
Initially the number of recorded letters plus the number still to be
scanned in the current suffix is $n-k$. A stay leaves it unchanged.
At a single-letter replacement the outgoing letter is less than the
incoming one. At a two-letter replacement the outgoing letters are
$-\beta,\alpha$ and the incoming letters $-\alpha,\beta$ with
$0<\alpha<\beta$. Indeed a signed swap inside the suffix that is a
Bruhat cover preserves the number of negative entries (a cover changes
that number by at most one by the subword property), and increases
length, so the positive value before the swap has larger absolute value.
For a swap across the cut, the assertion for a single letter is the
usual positive-root criterion for increasing length; the sign-change
case is immediate. At either possible edge label the number of outgoing
letters strictly below the label exceeds the number of incoming letters
strictly below it by one. The running total thus increases by one at
every edge. This proves the cardinality identity, equivalently
$|F|-|P|=k-d$. Hence $|b|=|x|+q-1$. The divided-difference identity
for \eqref{eq:explicit-weight} gives the claim (if $x$ is empty the
numerator has degree $q-1$). The negative $z$'s occur on at most one
side, so no $-z_i-z_j$ can occur.
\end{proof}

\begin{remark}[The isotropic-line case]
For $k=n-1$ there is a short direct proof of Theorem~\ref{thm:incoming}.
Here $A_k(v)$ is a singleton. Multiplication by $X_1$, the pullback of
the hyperplane on the projective space of symplectic lines, has diagonal
entry $y_b$ at $A_k(v)=\{b\}$. By equivariant Chevalley its off-diagonal
entries are precisely the labeled covers, with multiplicity one: the
weight is a coordinate weight of the minuscule standard representation
of type C. The successive singleton values $b_0,\ldots,b_d$ on every
such chain strictly increase, so no chain is discarded and its record is
exactly $\{b_0,\ldots,b_d\}$. In the expansion of $(1-X_1t)^{-1}$,
arbitrarily many diagonal steps at each visited vertex give the chain
series $t^d/\prod_{j=0}^d(1-y_{b_j}t)$. Multiply by
$\prod_{i=1}^n(1+y_i t)H_r(t)$ as in \eqref{eq:k-row-two-lifts};
cancel the negative recorded letters to obtain \eqref{eq:incoming-weight}.
\end{remark}

\begin{example}[Two chains with different records]\label{ex:incoming-records}
At $n=3$, $k=1$, the increasing chains from $[-1,2,3]$ to $[1,-2,3]$
are described by the table
\[
 \begin{array}{c|c|c|c}
 \text{intermediate vertex}&\text{labels}&D_\gamma&
       \text{weight at }p=3\\ \hline
 {[2,-1,3]} & (1,2) & \{-3,-2,1,2\} & 2y_1+(y_2-z_1)\\
 {[-2,1,3]}&(-1,2)&\{-3,-2,-1,2\}&y_2-z_1
 \end{array}
\]
Both have weight $1$ at $p=2$, giving the ordinary type C
multiplicity $2$. At $p=3$ the total is
$2\bigl(y_1+(y_2-z_1)\bigr)$. The corresponding type B coefficient
is $y_1+(y_2-z_1)$, not half of each displayed chain weight.
Proposition~\ref{prop:k-row-type-b} explains how to obtain such an
integral positive expression in general.
\end{example}

\section{Elementary operators and increasing chains}\label{sec:elementary-factorization}

\subsection{The ordered factorization}
The column formula above uses a complete symmetric function in the short
alphabet $X_1,\ldots,X_m$. Its generating series is the inverse of an
elementary generating series, so a factorization for the latter
implies the incoming-letter rule. We formulate that factorization directly;
it is proved in Section~\ref{sec:elementary-proof}.
Work in the finite type C Borel presentation of rank $n$, let $0\le k\le n$,
put $m=n-k$, and set
\[
 \Lambda_n=(n,n-1,\ldots,1,-1,\ldots,-n),\qquad
 A_k(v)=\{-v(i):k<i\le n\}.
\]
As before, $y_{-i}=-y_i$. For $b\in\Lambda_n$, define a linear operator
$D_b^{(k)}$ on the Schubert basis by
\begin{equation}\label{eq:letter-operator}
 D_b^{(k)}\C_v(x;y)=
 \begin{cases}
 y_b\C_v(x;y),&b\in A_k(v),\\[2pt]
 \displaystyle\sum_{\substack{v\lessdot w\\
 b\in A_k(w)\setminus A_k(v)}}\C_w(x;y),&b\notin A_k(v).
 \end{cases}
\end{equation}
The sum is over full type C Bruhat covers. Let $\mathcal P_k(t)$ mean the
operator obtained by applying the factors $1+tD_b^{(k)}$ to a class, in
 the displayed order of $\Lambda_n$, and write $M_f$ for multiplication
 by $f$.

\begin{theorem}[Elementary factorization]\label{thm:elementary-factorization}
As operators on the finite-rank equivariant Schubert basis,
\begin{equation}\label{eq:elementary-factorization}
 \mathcal P_k(t)
 = M_{\prod_{a=1}^{m}(1+tX_a)}
 = \sum_{p=0}^{m}t^p M_{e_p(X_1,\ldots,X_m)}.
\end{equation}
\end{theorem}

The factorization gives the following explicit coefficient
formula for the elementary multiplier, for $0\le p\le m$. Let
$\Gamma_k^\downarrow(u,w)$ be the labeled Bruhat chains from $u$ to $w$
whose labels strictly decrease as integers, equivalently appearing in the
displayed order $\Lambda_n$. For $\gamma\in\Gamma_k^\downarrow(u,w)$,
let $L(\gamma)$
be its edge-label set. While scanning $\Lambda_n$, let $v_b$ be the
current vertex immediately before processing $b$, and put
\[
 T_k(\gamma)=\{b\in\Lambda_n\setminus L(\gamma):b\in A_k(v_b)\},
 \qquad d=\ell(w)-\ell(u).
\]
Expanding the ordered product on the left of
\eqref{eq:elementary-factorization} gives
\begin{equation}\label{eq:elementary-chain-formula}
 e_p(X_1,\ldots,X_m)\C_u(x;y)
 =\sum_w\left(
 \sum_{\gamma\in\Gamma_k^\downarrow(u,w)}
 [t^{p-\ell(w)+\ell(u)}]\prod_{b\in T_k(\gamma)}(1+y_b t)
 \right)\C_w(x;y),
\end{equation}
where a coefficient with negative exponent is zero. Indeed, choosing an
edge-labeled factor contributes one degree in $t$, and at every unchosen
letter the factor is either $1$ or, if that letter is in the current
suffix set, its diagonal term $y_b t$.

\begin{lemma}\label{lem:letter-operator-quadratic}
For every signed letter $b$, $(D_b^{(k)})^2=y_bD_b^{(k)}$.
\end{lemma}
\begin{proof}
If $b\in A_k(v)$, the assertion follows from the diagonal action in
\eqref{eq:letter-operator}. Otherwise every term of $D_b^{(k)}\C_v$ is
indexed by a cover whose endpoint has $b$ in its suffix set, so applying
$D_b^{(k)}$ again multiplies each such term by $y_b$.
\end{proof}

Consequently,
\[
 (1-tD_b^{(k)})^{-1}
 =1+\frac{t}{1-y_b t}D_b^{(k)}.
\]
Inverting \eqref{eq:elementary-factorization} with $t$ replaced by $-t$
reverses the scan order and gives the increasing incoming-letter chains.
An edge labeled $b$ contributes $t/(1-y_b t)$; an unchosen letter
contributes $(1-y_b t)^{-1}$ precisely when it is in the current suffix
set. Thus the denominator is $\prod_{b\in D_\gamma}(1-y_b t)$, with
$D_\gamma$ as in the preceding subsection. Multiplying by the scalar
factor $\prod_{i=1}^n(1+y_i t)H_{k+1-p}(t)$ from
\eqref{eq:k-row-two-lifts} cancels the factors for recorded negative
letters and yields exactly the weight in \eqref{eq:incoming-weight}.
Hence Theorem~\ref{thm:elementary-factorization} implies
Theorem~\ref{thm:incoming}.

\begin{lemma}\label{lem:degree-one}
The degree-one part of \eqref{eq:elementary-factorization} holds:
$\sum_{b\in\Lambda_n}D_b^{(k)}=M_{X_1+\cdots+X_m}$.
\end{lemma}
\begin{proof}
On the diagonal,
\[
 \sum_{b\in A_k(v)}y_b
 =-\sum_{i=k+1}^n y_{v(i)}
 =\left.(X_1+\cdots+X_m)\right|_v,
\]
and for each Bruhat cover $v\lessdot w$ the coefficient on the left is
$|A_k(w)\setminus A_k(v)|$. A check of the sign-change, ordinary-swap,
and signed-swap root cases shows that this is the sum of the type C
equivariant Chevalley coefficients for $X_1,\ldots,X_m$.
\end{proof}

The operators $D_b^{(k)}$ do not commute: in rank three at $k=0$,
starting at the identity and specializing $y_i=1$, applying $D_2^{(0)}$
then $D_1^{(0)}$ gives zero, whereas applying them in the reverse order
gives $\C_{[-2,1]}$. So the scan order in
\eqref{eq:elementary-factorization} matters.

\begin{remark}[Type B normalization]
The factor $2^{s(w)-s(u)-\mathbf1_{p>k}}$ in
Corollary~\ref{cor:k-row-type-a} need not preserve positivity
chain by chain: it can be $1/2$. The interval formula in
Section~\ref{sec:general-row-incidence} resolves this issue.
Proposition~\ref{prop:k-row-type-b} gives an integral positive
expression without assuming that individual chain weights are even.

Kirillov and Maeno \cite{kirillovmaeno2003bracket} give related ordinary
Pieri formulas for certain special type B classes using bracket algebras.
\end{remark}

\subsection{Proof of the elementary factorization}\label{sec:elementary-proof}

Throughout this subsection $0\le k<n$; for $k=n$ both sides of
\eqref{eq:elementary-factorization} are the identity. Write
$\sigma_v=\C_v(x;y)$ and let $\mathcal H$ be the free $\mathbb Z[y]$-module with
basis $\{\sigma_v:v\in W_n\}$, the $T$-equivariant cohomology of the
complete flag variety. All operators below are $\mathbb Z[y][t]$-linear
and are given by their matrices in this basis.

\subsubsection{Outgoing operators and duality}
It is convenient to replace each letter $b$ by the value $c=-b$. Put
\[
 V(v)=\{v(i):k<i\le n\}=-A_k(v),\qquad Y_c=y_{-c},
\]
let $\chi_c\sigma_v=[c\in V(v)]\sigma_v$ and $\bar\chi_c=1-\chi_c$, and set
\[
 U_c\sigma_v=\sum_{\substack{v\lessdot w\\ c\in V(v)\setminus V(w)}}\sigma_w,
 \qquad \mathcal E_c=Y_c\chi_c+U_c .
\]
Thus $U_c$ follows the covers along which the value $c$ \emph{leaves}
the window $V$. Order the values $-n<\cdots<-1<1<\cdots<n$, and let
$\mathcal O_k(t)$ be the operator obtained by applying the factors
$1+t\mathcal E_c$ in increasing order of $c$, the factor for $c=-n$
first. Since $\chi_cU_c=0=U_c\bar\chi_c$, we have $\mathcal E_c^2=Y_c\mathcal E_c$.

\begin{theorem}[Outgoing factorization]\label{thm:outgoing-factorization}
In type C, $\mathcal O_k(t)=M_{\prod_{a=1}^m(1+tX_a)}$.
\end{theorem}

The two factorizations are related by duality. Let
$\int:\mathcal H\to\mathbb Z[y]$ be equivariant integration and $\sigma^w$ the
opposite Schubert classes, so that $\int\sigma_u\sigma^w=\delta_{uw}$.
The Weyl group acts on $\mathcal H$ from the left by
$(w\cdot g)|_v=w\bigl(g|_{w^{-1}v}\bigr)$, where $w$ acts on $\mathbb Z[y]$
by $w(y_c)=y_{w(c)}$. This action is by ring automorphisms, semilinear
over $\mathbb Z[y]$, compatible with $\int$ up to the same twist, and it
fixes each $X_a$ since $X_a|_v=-y_{v(n+1-a)}$. Moreover
$\sigma^w=w_0\cdot\sigma_{w_0w}$ \cite{knutson2003noncomplex}.

\begin{proof}[Proof of Theorem~\ref{thm:elementary-factorization}]
Let $f=\prod_{a=1}^m(1+tX_a)$ and let $c_u^w(y)$ be the coefficient of
$\sigma_w$ in $f\sigma_u$. In type C, $w_0=-1$ is central and acts on
$y$ by $y\mapsto-y$. Since $w_0$ fixes $f$,
\[
 c_u^w(y)=\int f\sigma_u\sigma^w
 =\int w_0\cdot\bigl(f\sigma^{w_0u}\sigma_{w_0w}\bigr)
 =c_{w_0w}^{w_0u}(-y).
\]
By Theorem~\ref{thm:outgoing-factorization}, $c_{w_0w}^{w_0u}$ is the
sum over the scans of $\mathcal O_k(t)$ from $w_0w$ to $w_0u$. Read such
a scan backwards and negate all vertices. Since $A_k(-z)=V(z)$, a cover
$z\lessdot z'$ along which $c$ leaves $V$ becomes the cover
$-z'\lessdot-z$ along which the letter $b=c$ enters $A_k$, and a
diagonal factor $Y_c(-y)=y_c$ at $z$ becomes the diagonal factor $y_b$
at $-z$ with $b\in A_k(-z)$. The increasing scan in $c$ becomes the scan
of the letters in the order $\Lambda_n$. This is a bijection onto the
scans of $\mathcal P_k(t)$ from $u$ to $w$ preserving weights, so the
coefficient of $\sigma_w$ in $\mathcal P_k(t)\sigma_u$ is $c_u^w(y)$.
\end{proof}

\subsubsection{The left Weyl group action}
The simple reflections of $W_n$ act on values: $s_0$ exchanges $\pm1$,
and $s_i$ ($i\ge1$) exchanges $i\leftrightarrow i+1$ and
$-i\leftrightarrow-i-1$. Each such $s$ exchanges one or two pairs $a<b$
of values that are \emph{adjacent} in the order of values:
$(-1,1)$ for $s_0$, and $(i,i+1)$, $(-i-1,-i)$ for $s_i$. These are
exactly the pairs of consecutive factors of $\mathcal O_k(t)$, and this
is the reason for the scan order. For a simple reflection $s$ put
$\theta_s=\sigma_s|_s$. In our normalization,
$\theta_{s_0}=2y_1$ and $\theta_{s_i}=y_{i+1}-y_i$ for $i>0$.
Thus $\theta_s=Y_a-Y_b$ for each adjacent pair $a<b$ exchanged by $s$.
The left action is \cite{knutson2003noncomplex}
\begin{equation}\label{eq:left-action}
 s\cdot\sigma_w=
 \begin{cases}
  \sigma_w-\theta_s\sigma_{sw},&sw<w,\\
  \sigma_w,&sw>w.
 \end{cases}
\end{equation}
Let $R_s\sigma_v=[sv<v]\sigma_{sv}$. For
$g=\sum_vg_v\sigma_v$ put $g^s=\sum_vs(g_v)\sigma_v$, and for an operator
$O$ let $O^s$ be the operator whose matrix entries are those of $O$ with
$s$ applied. Then $s\cdot g=(1-\theta_sR_s)g^s$ and
$(Og)^s=O^sg^s$, so
\begin{equation}\label{eq:twisted-commute}
 s\cdot(Og)=O(s\cdot g)\ \text{for all }g
 \iff
 O(1-\theta_sR_s)=(1-\theta_sR_s)O^s .
\end{equation}
Note that $\mathcal E_c^s=Y_{s(c)}\chi_c+U_c$, since $s(y_{-c})=y_{-s(c)}$.

\subsubsection{Local cover identities}
Represent $x\in W_n$ by its word on the positions
$-n<\cdots<-1<1<\cdots<n$, with $x(-i)=-x(i)$, and write
$\mathrm{pos}_x(c)$ for the position of the value $c$. Then $V(x)$ is
the set of values in positions $>k$. Every reflection exchanges the
entries in two positions $P<Q$ and simultaneously those in $-Q,-P$
(a single exchange if $P=-Q$). The covering relation in
\cite{incitti2005bruhat} gives the following necessary conditions
when this reflection takes $x$ to a cover:
\begin{enumerate}
 \item[(C1)] $x(P)<x(Q)$;
 \item[(C2)] no position $R$ with $P<R<Q$ has $x(P)<x(R)<x(Q)$; and
 \item[(C3)] if $P<0<Q$ and $P\ne-Q$, then $x(-P)$ and $x(Q)$ have
 opposite signs.
\end{enumerate}
Conditions (C1) and (C2) are unchanged if $(P,Q)$ is
replaced by $(-Q,-P)$. In
particular, a cover moves the larger of the two exchanged values
leftward. If $s$ exchanges the adjacent values $a<b$, then $sx$ is $x$
with the positions of $a,b$ (and of $-a,-b$) exchanged, and $sx>x$ if
and only if $\mathrm{pos}_x(a)<\mathrm{pos}_x(b)$. Since $V(sx)=sV(x)$,
the operators satisfy $R_s\chi_c=\chi_{s(c)}R_s$.

\begin{lemma}\label{lem:R-commute}
Let $s$ be simple. If $s(c)=c$ then $R_sU_c=U_cR_s$. If $s$ exchanges
the adjacent values $a<b$, then
\[
 R_sU_a=U_bR_s-\chi_a\bar\chi_b,\qquad
 R_sU_b=U_aR_s+\chi_b\bar\chi_a .
\]
\end{lemma}
\begin{proof}
Compare $R_sU_c\sigma_v=\sum[sw<w]\sigma_{sw}$, over covers $v\lessdot w$
along which $c$ leaves $V$, with
$U_{s(c)}R_s\sigma_v=[sv<v]\sum\sigma_{w'}$, over covers
$sv\lessdot w'$ along which $s(c)$ leaves $V$. If $sv<v$ and $sw<w$,
then $v\lessdot w$ if and only if $sv\lessdot sw$, by the
$Z$-property of Bruhat order, a consequence of the lifting property
\cite[Prop.~2.2.7]{bjornerbrenti2005},
and $c$ leaves along the first exactly when $s(c)$ leaves along the
second, because $V(sx)=sV(x)$. These terms match under $w'=sw$, and
they exhaust the terms on the right with $sw'>w'$.

Two kinds of terms remain. If $sv>v$ and $sw<w$, the lifting property
\cite[Prop.~2.2.7]{bjornerbrenti2005} gives $v\le sw$, so $w=sv$ by
length. The value $c$ leaves $V$ along $v\lessdot sv$ only if
$c\in V(v)$ and $s(c)\notin V(v)$. For $s(c)=c$ this never happens. For
$c=a$ it would need $a\in V(v)\not\ni b$, which forces $sv<v$. For $c=b$
it means $b\in V(v)\not\ni a$, and then $sv>v$ holds automatically. This
gives the term $\chi_b\bar\chi_a$ on the left.

On the right, if $sv<v$ and $sw'<w'$, the lifting property applied to
$sv<w'$ gives $v\le w'$, so $w'=v$. The value $s(c)$ leaves $V$ along
$sv\lessdot v$ only if $c\in V(v)$ and $s(c)\notin V(v)$. As before,
this happens only for $c=a$, with $a\in V(v)\not\ni b$, and it gives the
term $-\chi_a\bar\chi_b$.
\end{proof}

\begin{lemma}\label{lem:local-covers}
Let $s$ exchange the adjacent values $a<b$, and let $x\in W_n$ satisfy
$\mathrm{pos}_x(a)<\mathrm{pos}_x(b)$.
\begin{enumerate}
 \item[(a)] If $a,b\in V(x)$, then $b$ leaves $V$ along no cover of $x$.
 \item[(b)] If $a\notin V(x)\ni b$, then the only cover of $x$ along which
 $b$ leaves and $a$ enters $V$ is $x\lessdot sx$.
 \item[(c)] If $a,b\in V(x)$ and $x\lessdot y\lessdot z$, where $a$ leaves
 $V$ along the first cover and $b$ along the second, then $z=sy$.
\end{enumerate}
\end{lemma}
\begin{proof}
(a) Suppose $b$ moves from $\mathrm{pos}_x(b)>k$ to a position $P\le k$.
By (C1) the value $d=x(P)$ satisfies $d<b$. Moreover $d\ne a$, since
$\mathrm{pos}_x(a)>k$. Since no value
lies strictly between $a$ and $b$, we get $d<a$. But $a$ sits in
position $\mathrm{pos}_x(a)$, strictly between $P$ and $\mathrm{pos}_x(b)$,
contradicting (C2).

(b) Let the cover move $b$ to the position $P$, so the changed positions
are $P$, $\mathrm{pos}_x(b)$ and their negatives. For $a$ to enter $V$, it
must move. If $x(P)=a$, the cover is $sx$. If $a$ is in position
$-P$, it moves to $-\mathrm{pos}_x(b)<-k$ and does not enter $V$. The
remaining possibility $a=-b$ occurs only for $s=s_0$, with $a=-1$ moving
to $-P>k$. Then $x(P)<1$ and $x(P)\ne-1$ give $x(P)\le-2$, so $x(-P)>0$
and $x(\mathrm{pos}_x(b))=1>0$, contradicting (C3).

(c) Put $p_a=\mathrm{pos}_x(a)$ and $p_b=\mathrm{pos}_x(b)$. The first
cover moves $a$ to a position $P_a\le k$. By (a) the
first cover does not move $b$: the only positions it changes besides
$P_a,p_a$ are $-P_a,-p_a$, and $b$ cannot be in position $-p_a<0$, while
$b$ in position $-P_a$ would move to $-p_a$ and leave $V$. By (C1) and (C2) the value $c=x(P_a)$ satisfies $c<a$, and no value of
$(c,a)$ lies in a position of $(P_a,p_a)$. Now $y(p_a)=c$. The second
cover moves $b$ to a position $P'\le k$, with $d=y(P')<b$, and no value
of $(d,b)$ lies in a position of $(P',p_b)$. If $d=a$, the second cover
exchanges the positions of $a$ and $b$, so $z=sy$. Otherwise $d<a$ by
adjacency, and $P_a<P'$ since otherwise $a$ would block. The value $c$
lies in position $p_a\in(P',p_b)$, so $c<d<a$. If
$P'\notin\{-P_a,-p_a\}$, then $x(P')=d$ blocks the first cover. If
$P'=-P_a$, then $d=-a$ gives $a>0$, and $P_a<0$; the first cover is a
crossing exchange with $x(-P_a)=-c>a>0$ and $x(p_a)=a>0$, contradicting
(C3). If $P'=-p_a$, then $d=-c$ gives $c<0$, and again $x(-P_a)=-c>0$
and $x(p_a)=a>0$, contradicting (C3).
\end{proof}

\subsubsection{Commuting adjacent operator blocks}

\begin{lemma}\label{lem:block}
Let $s$ be simple. If $s(c)=c$, then
$(1+t\mathcal E_c)(1-\theta_sR_s)=(1-\theta_sR_s)(1+t\mathcal E_c^s)$.
If $s$ exchanges the adjacent values $a<b$ and $\theta_s=Y_a-Y_b$, then
\[
 (1+t\mathcal E_b)(1+t\mathcal E_a)(1-\theta_sR_s)
 =(1-\theta_sR_s)(1+t\mathcal E_b^s)(1+t\mathcal E_a^s).
\]
\end{lemma}
\begin{proof}
For $s(c)=c$ we have $\mathcal E_c^s=\mathcal E_c$, and $\mathcal E_c$
commutes with $R_s$ by Lemma~\ref{lem:R-commute}. Now let
$\theta=Y_a-Y_b$, $\mathcal E=\mathcal E_a+\mathcal E_b$, and
$F_a=-\chi_a\bar\chi_b$, $F_b=\chi_b\bar\chi_a$. Lemma~\ref{lem:R-commute}
and $R_s\chi_c=\chi_{s(c)}R_s$ give
$R_s\mathcal E^s_c=\mathcal E_{s(c)}R_s+F_c$ for $c\in\{a,b\}$.

\emph{Degree one.} We need
$\mathcal E-\mathcal E^s=\theta(\mathcal ER_s-R_s\mathcal E^s)$. The
left side is $\theta(\chi_a-\chi_b)$, and the right side is
$-\theta(F_a+F_b)=\theta(\chi_a\bar\chi_b-\chi_b\bar\chi_a)
=\theta(\chi_a-\chi_b)$.

\emph{Degree two.} We need
$\mathcal E_b\mathcal E_a-\mathcal E_b^s\mathcal E_a^s
=\theta(\mathcal E_b\mathcal E_aR_s-R_s\mathcal E_b^s\mathcal E_a^s)$.
A direct expansion shows that the left side is
$\theta(U_b\chi_a-\chi_bU_a)$. On the right,
\[
 R_s\mathcal E_b^s\mathcal E_a^s
 =\mathcal E_a\mathcal E_bR_s+\mathcal E_aF_a+F_b\mathcal E_a^s .
\]
Collect terms by their coefficients $Y_a$, $Y_b$ and $1$. Using
$\chi_aU_a=0=U_a\bar\chi_a$, the identity follows from the three
relations
\[
 \text{(i) }[U_b,\chi_a]R_s=-\chi_a\bar\chi_b,\qquad
 \text{(ii) }[\chi_b,U_a]R_s=0,\qquad
 \text{(iii) }U_b\chi_a-U_a\bar\chi_b=[U_b,U_a]R_s .
\]
For $s=s_0$ one has $Y_b=-Y_a$, but proving (i)--(iii) separately
still suffices. Apply each relation to $\sigma_v$. If $sv>v$, every
right side vanishes. In (i), $a\in V(v)\not\ni b$ would force $sv<v$.
In (iii), if $a\in V(v)$ then $b\in V(v)$ and $U_b\sigma_v=0$ by
Lemma~\ref{lem:local-covers}(a); if $a\notin V(v)$ then
$U_a\sigma_v=0$. So assume $sv<v$ and put $x=sv$, so that
$\mathrm{pos}_x(a)<\mathrm{pos}_x(b)$. In particular $a\in V(x)$
implies $b\in V(x)$.

(i) The left side is
$\sum(\chi_a(x)-\chi_a(y))\sigma_y$ over covers $x\lessdot y$ along which
$b$ leaves $V$. If $b\notin V(x)$, or $a,b\in V(x)$
(Lemma~\ref{lem:local-covers}(a)), there are no terms and the right side
$-[b\in V(x)\not\ni a]\sigma_v$ also vanishes. If $a\notin V(x)\ni b$,
the left side is minus the sum over covers along which $b$ leaves and
$a$ enters, which is $-\sigma_{sx}=-\sigma_v$ by
Lemma~\ref{lem:local-covers}(b).

(ii) If $U_a\sigma_x\ne0$, then $a,b\in V(x)$, and by
Lemma~\ref{lem:local-covers}(a) the value $b$ stays in $V$ along every
cover along which $a$ leaves.

(iii) If $a,b\notin V(x)$, both sides vanish. If $a\notin V(x)\ni b$,
then $U_a\sigma_x=0$, and a cover $x\lessdot y$ with $b$ leaving
contributes to $U_aU_b\sigma_x$ only if $a$ enters, that is $y=sx=v$.
Hence the right side is $-U_a\sigma_v$; since $b\notin V(v)$, this is the
left side. If $a,b\in V(x)$, then $U_b\sigma_x=0$, and we must show
$U_bU_a\sigma_x=U_b\sigma_{sx}$. By Lemma~\ref{lem:local-covers}(c),
every chain $x\lessdot y\lessdot z$ counted on the left has $z=sy$. Here
$a\notin V(y)\ni b$ gives $sy>y$. Conversely, let $sx\lessdot z$ be a
cover along which $b$ leaves. By (C3) a single cover cannot remove both
$a$ and $b$ from $V$ (for $s\ne s_0$ they have the same sign; for $s_0$
they are never both in $V$). Hence $a\in V(z)\not\ni b$, so $sz<z$. By
the $Z$-property, $x\le sz$, and $x\lessdot sz\lessdot z$ is a chain with
$a$ leaving and then $b$ leaving, because $V(sz)=sV(z)$. The maps
$(y,z)\mapsto z$ and $z\mapsto(sz,z)$ are mutually inverse.
\end{proof}

\subsubsection{Completion of the factorization}

\begin{proof}[Proof of Theorem~\ref{thm:outgoing-factorization}]
Let $M=M_f$ with $f=\prod_{a=1}^m(1+tX_a)$. Since the left action is by
ring automorphisms fixing $f$, $M$ satisfies
\eqref{eq:twisted-commute} for every simple $s$.
The identity $\theta_s=Y_a-Y_b$ allows us to apply
Lemma~\ref{lem:block} to every fixed factor and to every
consecutive pair of factors exchanged by $s$. Moving $1-\theta_sR_s$
through $\mathcal O_k(t)$ from right to left gives
$\mathcal O_k(t)(1-\theta_sR_s)=(1-\theta_sR_s)\mathcal O_k(t)^s$.
Thus $\Phi=\mathcal O_k(t)$ also satisfies \eqref{eq:twisted-commute}.

We show $\Phi\sigma_u=M\sigma_u$ by descending induction on $\ell(u)$. The
class $\sigma_{w_0}$ is supported at the single fixed point $w_0$, so
$M\sigma_{w_0}=f|_{w_0}\sigma_{w_0}$. No cover starts at $w_0$, so
$\Phi\sigma_{w_0}=\prod_{c\in V(w_0)}(1+tY_c)\sigma_{w_0}$, which is the
same. If $u\ne w_0$, choose a simple $s$ with $su>u$. By
\eqref{eq:left-action}, $\theta_s\sigma_u=\sigma_{su}-s\cdot\sigma_{su}$.
Both $\Phi$ and $M$ are $\mathbb Z[y]$-linear and commute with the left
action, so
\[
 \theta_s(\Phi-M)\sigma_u
 =(\Phi-M)\sigma_{su}-s\cdot\bigl((\Phi-M)\sigma_{su}\bigr)=0
\]
by induction. Since $\mathcal H$ is torsion free over $\mathbb Z[y]$ and
$\theta_s\ne0$, $\Phi\sigma_u=M\sigma_u$.
\end{proof}

\begin{corollary}[Type B]\label{cor:factorization-type-b}
Theorems~\ref{thm:outgoing-factorization}
and~\ref{thm:elementary-factorization} hold for the type B classes
$\B_v(x;y)$, provided each sign-change cover $v\lessdot w$ (with
$w=vs_{e_i}$) is counted twice in $U_c$ and in $D_b^{(k)}$.
\end{corollary}
\begin{proof}
As recalled above, $\B_v(x;y)=2^{-s(v)}\C_v(x;y)$, where $s(v)$ counts negative entries.
Thus the type B matrix of $M_f$ is the type C matrix conjugated by
$\mathrm{diag}(2^{s(v)})$, which multiplies each chain by
$2^{s(w)-s(u)}$. By (C1) and (C3), a sign-change cover increases $s$ by
one and every other cover preserves $s$.
\end{proof}

By the discussion following Lemma~\ref{lem:letter-operator-quadratic},
Theorem~\ref{thm:elementary-factorization} implies
Theorem~\ref{thm:incoming}. Setting $y=0$ in
Theorem~\ref{thm:outgoing-factorization} gives the ordinary rule: the
coefficient of $\sigma_w$ in $e_p(X_1,\ldots,X_m)\sigma_u$ is the number
of pairs consisting of a saturated chain $u=v_0\lessdot\cdots\lessdot v_p=w$
and values $c_1<\cdots<c_p$ with $c_j\in V(v_{j-1})\setminus V(v_j)$.

\begin{remark}[Type D]\label{rem:factorization-type-d}
The proof uses the fact that every left simple reflection exchanges
pairs of values that are adjacent in the scan order. In type D the fork
reflection exchanges $1\leftrightarrow-2$ and $2\leftrightarrow-1$,
while $s_1$ exchanges $1\leftrightarrow2$ and $-1\leftrightarrow-2$.
No linear order of $\{\pm1,\pm2\}$ makes all four pairs adjacent,
so the local commutation argument does not transfer to type D.
Already at $y=0$ the natural scan order fails: for $n=3$, $k=1$,
$u=[3,2,1]$ and $w=[1,-3,-2]$, the coefficient of $\mathfrak D_w(x;y)$ in
$e_2(X_1,X_2)\mathfrak D_u(x;y)$ is $1$, while the
type D analogue of the ordinary rule above gives $0$.
\end{remark}

\section{Interval formulas and positivity for general columns}
\label{sec:general-row-incidence}

The proof of Theorem~\ref{thm:equivariant-incidence} extends to the
rank-$m$ tautological isotropic subbundle, where $m=n-k$. This determines
the equivariant weights from ordinary multiplicities, but does not by
itself identify those multiplicities with increasing chains.
For $u\le w$ put
\[
 d=\ell(w)-\ell(u),\qquad
 \mathcal A=\mathcal A_k(u,w)=\bigcup_{u\le v\le w}A_k(v).
\]
The union is over the whole Bruhat interval, not just its $k$-Bruhat
chains. Let $N^{C,k}_{u,d}(w)$ be the coefficient of $\C_w(x;0)$ in
the ordinary finite-rank product
$\C_u(x;0)h_d(X_1,\ldots,X_m)$. Thus $N^{C,k}_{u,0}(u)=1$;
for $1\le d\le n+k$ this is the ordinary $k$-column multiplicity, and
for $d>n+k$ it is zero.

\begin{theorem}[General-column interval formula]\label{thm:k-interval}
The coefficient $c^{w,\C}_{u,v_{k,p}}(y;z)$ vanishes unless $u\le w$.
For $u\le w$, $1\le p\le n+k$, and $N=N^{C,k}_{u,d}(w)$, one has
\begin{equation}\label{eq:k-interval}
 c^{w,\C}_{u,v_{k,p}}(y;z)
 =N[t^{p-d}]
 \frac{\prod_{i=1}^n(1+y_it)\,H_{k+1-p}(t)}
      {\prod_{b\in\mathcal A}(1-y_bt)}.
\end{equation}
If $N>0$, then
\[
 h=|\mathcal A|-m-d\ge0,\qquad 2^h\mid N.
\]
In particular, $N=0$ implies vanishing in every column degree.
\end{theorem}
\begin{proof}
Write $V_m$ for the tautological subbundle with Chern roots
$-X_1,\ldots,-X_m$, and set
\[
 a_n(t)=\prod_{i=1}^n(1+y_it),\qquad
 b_k(t)=\prod_{i=k+1}^n(1+y_it),\qquad
 \mathcal Q_k(t)=\frac{a_n(t)}{c_t^T(V_m)}.
\]
At a fixed point $v$, this series is $a_n(t)/v(b_k(t))$.
Consequently, if
$\sigma_u\mathcal Q_k(t)=\sum_wG_u^{w,k}(t)\sigma_w$, the same
twisted nil-Hecke evaluation as in \eqref{eq:q-conjugation} gives
\begin{equation}\label{eq:k-cauchy-action}
 G_u^{w,k}(t)
 =\sigma_u\bigl(a_n(t)\partial_w b_k(t)^{-1}\bigr).
\end{equation}
More precisely, $(b_k/a_n)\mathcal Q_k$ is group-like for the balanced
coproduct; the extra left scalar $a_n/b_k$ must be retained.
For $k>0$, conjugation by $b_k$ fixes every simple divided difference
except $\partial_k$, for which
\[
 b_k(t)\partial_k b_k(t)^{-1}
 =\frac{1+y_{k+1}t}{1+y_kt}\partial_k+\frac{t}{1+y_kt}.
\]
Thus the middle-coefficient action remains essential.

Equivariant duality gives $G_u^{w,k}(t)=\int_R^T\mathcal Q_k(t)$,
where $R=X^u\cap X_w$. Consider
$q:\mathbb P(V_m|_R)\longrightarrow\mathbb P(\mathbb C^{2n})$.
Its image has coordinate span $\mathbb P(K)$, with one weight $-y_b$
for each $b\in\mathcal A$, by the same coordinate-line argument used
in Theorem~\ref{thm:equivariant-incidence}.
If $q$ drops dimension, its cycle pushforward is zero. Otherwise its
generic degree is some $e>0$, and its image has codimension
$h=|\mathcal A|-m-d$. The paired-weight cone argument gives
$[q(\mathbb P(V_m|_R))]_T=\beta(2H)^h$ with $\beta>0$.
It applies equally when some pairs of coordinate weights are both
absent: those coordinates are simply omitted from $K$.
The projective bundle formula therefore gives
\[
 G_u^{w,k}(t)
 =e\beta\,2^h t^d
   \frac{a_n(t)}{\prod_{b\in\mathcal A}(1-y_bt)}.
\]
At degree $d$, forgetting equivariance identifies $e\beta\,2^h=N$.
In the dimension-dropping case $N=0$, and conversely $e,\beta>0$
exclude $N=0$ in the generically finite case. Finally apply the column
identity \eqref{eq:k-row-two-lifts}.
\end{proof}

\begin{corollary}[Positive weights in the interval formula]\label{cor:k-interval-positive}
Suppose $N>0$ and $q=p-d\ge0$. Put $r=k+1-p$ and
\[
 P=\{i>0:i\in\mathcal A\},\qquad
 F=\{1\le i\le n:-i\notin\mathcal A\}.
\]
There exists a subset $J\subseteq P\setminus F$ of size $h$.
Choose any such subset. For $S\subseteq J$, put
\[
 P_S=P\setminus(J\setminus S),\qquad F_S=F\cup S,
\]
and form the lists
\[
 x_S=(y_{P_S},-z_1,\ldots,-z_{\max(r,0)}),\qquad
 b_S=(y_{F_S},-z_1,\ldots,-z_{\max(-r,0)}),
\]
with each set listed in increasing order. Then
\begin{equation}\label{eq:k-interval-positive}
 c^{w,\C}_{u,v_{k,p}}(y;z)
 =\frac{N}{2^h}\sum_{S\subseteq J}W_q(x_S;b_S),
\end{equation}
with the empty-node convention of Lemma~\ref{lem:incoming-weight}.
This proves type C triple positivity for every $k$-column without using
Theorem~\ref{thm:incoming}.
\end{corollary}
\begin{proof}
The cone ideal in the preceding proof is extended from the polynomial
ring in the opposite-coordinate products, indexed by $P\setminus F$.
Its height is $h$, so $h\le|P\setminus F|$.
After cancelling the factors for negative letters, the rational factor
in \eqref{eq:k-interval} is
\[
 \frac{\prod_{i\in F}(1+y_it)}
      {\prod_{i\in P}(1-y_it)}H_r(t).
\]
For each $i\in J$ use
\[
 \frac{2}{1-y_it}=1+\frac{1+y_it}{1-y_it}.
\]
The $2^h$ resulting summands have numerator indices $F_S$ and
denominator indices $P_S$. Since
$|F|-|P|=k-d-h$, they satisfy $|F_S|-|P_S|=k-d$ and hence
$|b_S|=|x_S|+q-1$. The divided-difference identity underlying
\eqref{eq:explicit-weight} identifies their degree-$q$ coefficients
with $W_q(x_S;b_S)$. The negative $z$'s occur on at most one side,
so every factor is $y_i+y_j$ or $y_i-z_j$. Finally $N/2^h$ is a
nonnegative integer by Theorem~\ref{thm:k-interval}.
\end{proof}

\begin{proposition}[Type B positivity for every $k$-column]\label{prop:k-row-type-b}
The coefficients $c^{w,\B}_{u,v_{k,p}}(y;z)$ lie in
$\mathbb Z_{\ge0}[y_a][y_i-z_j]$ for every $k$ and $1\le p\le n+k$.
\end{proposition}
\begin{proof}
Retain $d,N,h$ from Theorem~\ref{thm:k-interval}, and put $q=p-d$.
The standard normalization gives
\[
 c^{w,\B}_{u,v_{k,p}}
 =2^{s(w)-s(u)-\mathbf 1_{p>k}}\,
   c^{w,\C}_{u,v_{k,p}},
\]
where $s(v)$ is the number of negative entries. We may assume
$u\le w$, $N>0$, and $q=p-d\ge0$, since the other coefficients vanish.
Since $s$ is
nondecreasing along Bruhat order, Corollary~\ref{cor:k-interval-positive}
settles every case except $s(w)=s(u)$, $p>k$, and $N>0$. There
$c^{w,\B}_{u,v_{k,p}}=\tfrac12c^{w,\C}_{u,v_{k,p}}$. A positive
expression for $2c$ does not by itself give one for $c$, because the
generators $y_a$, $y_i-z_j$ are not algebraically independent. We
use the interval formula instead.

If $h\ge1$, apply the splitting in the proof of
Corollary~\ref{cor:k-interval-positive} to only $h-1$ elements of $J$.
Write $J'$ for this subset, and define $P_S,F_S$ using $J'$ in place
of $J$. Now $|F_S|-|P_S|=k-d-1$, one less than in the type C
path formula. Insert a zero constant:
\[
 x_S=y_{P_S},\qquad
 b'_S=(0,y_{F_S},-z_1,\ldots,-z_{p-k-1}).
\]
Then $|b'_S|=|x_S|+q-1$, and
\[
 c^{w,\B}_{u,v_{k,p}}
   =\frac{N}{2^h}\sum_{S\subseteq J'}W_q(x_S;b'_S).
\]
The zero constant does not change the generating series, but is
essential for its degree-$q$ path expansion. A stay using it contributes
a bare $y_i$, which is an allowed type B generator.
If $h=0$ and $N$ is even, use
$(N/2)W_q(x_\varnothing;b_\varnothing)$.

Suppose finally that $h=0$ and $N$ is odd. Split $\{1,\ldots,n\}$ into
the sets $D$, $K$, $S$, and $E$ of indices $i$ for which, respectively,
both $\pm i$, neither, only $i$, or only $-i$ lie in $\mathcal A$.
The rational factor in \eqref{eq:k-interval} is
\[
 G(t)R_S(t)H_r(t),\qquad
 G=\frac{\prod_{i\in K}(1+y_it)}{\prod_{i\in D}(1-y_it)},\quad
 R_S=\prod_{i\in S}\frac{1+y_it}{1-y_it},
\]
and $h=0$ gives $|K|-|D|=n-|\mathcal A|=k-d$.
By Section~\ref{sec:ordinary-data}, the type B triple coefficients
lie in $\mathbb Z[y,z]$. Set $z=0$, so $H_r=1$ for $r\le0$, and
reduce modulo $2$. Since $N$ is odd and $R_S\equiv1$, integrality in the degrees
$p=k+1,\ldots,n+k$ forces the coefficients of $G$ in degrees
$k-d+1,\ldots,n+k-d$ to be even. Thus $G\equiv T$ through degree $n+k-d$
for a polynomial $T$ of degree at most $k-d$ (with $T=0$ if $k-d<0$).
Multiplying by
$\prod_{i=1}^n(1-y_it)$ gives two polynomials of degree at most
$n+k-d$ that agree through that degree. Hence
$G\equiv T$ in $\mathbb F_2[y][t]$. The factors $1+y_it$ are pairwise
coprime irreducibles, and $D\cap K=\varnothing$, so $D=\varnothing$.

Now $G=\prod_{i\in K}(1+y_it)$, and for $p>k$ the factor
$H_r=\prod_{j=1}^{p-k-1}(1-z_jt)$ is a polynomial. Their product has
degree $q-1$. Therefore the constant $1$ in $R_S$ contributes nothing
in degree $q$, and
\[
 c^{w,\B}_{u,v_{k,p}}
 =N\sum_{i\in S}y_i\,[t^{q-1}]\,
 \frac{GH_r}{1-y_it}\prod_{j\in S,\,j<i}\frac{1+y_jt}{1-y_jt},
\]
by the telescoping identity
$(R_S-1)/2=\sum_{i\in S}\frac{y_it}{1-y_it}R_{\{j\in S:j<i\}}$.
Each coefficient is a weight $W_{q-1}$ from \eqref{eq:explicit-weight}.
Its nodes are $y_j$ for $j\in S$ with $j\le i$. Its constants are
$y_K$, $y_j$ for $j\in S$ with $j<i$, and $-z_1,\ldots,-z_{p-k-1}$.
Every factor is therefore $y_a$, $y_a+y_b$, or $y_a-z_j$.
\end{proof}

\begin{proposition}[The chain identity]\label{prop:incoming-record-balance}
For every interval $[u,w]$, the following polynomial identity holds:
\begin{equation}\label{eq:incoming-record-balance}
 \sum_{\gamma\in\Gamma_k^\uparrow(u,w)}
       \prod_{b\in\mathcal A_k(u,w)\setminus D_\gamma}(1-y_bt)
 =N^{C,k}_{u,d}(w).
\end{equation}
Here $\Gamma_k^\uparrow(u,w)$ is the set of its increasing incoming-letter
chains, including the empty chain when $u=w$.
\end{proposition}
\begin{proof}
Every recorded letter occurs at a vertex of $[u,w]$, so
$D_\gamma\subseteq\mathcal A$. Put $h=|\mathcal A|-m-d$.
If $h<0$, Lemma~\ref{lem:incoming-weight} excludes such chains and
the incidence map drops dimension, so both sides are zero.
Assume $h\ge0$. Before cancelling the negative letters,
the contribution of $\gamma$ in Theorem~\ref{thm:incoming} is
\[
 [t^{p-d}]
 \frac{a_n(t)H_{k+1-p}(t)}
      {\prod_{b\in D_\gamma}(1-y_bt)}.
\]
Let $\Delta(t)$ be the left side of \eqref{eq:incoming-record-balance}
minus the right side. Comparing Theorem~\ref{thm:incoming} with
\eqref{eq:k-interval} and putting the summands over a common denominator
gives, for every allowed degree $p$,
\[
 [t^{p-d}]
 \frac{\Delta(t)\,a_n(t)H_{k+1-p}(t)}
      {\prod_{b\in\mathcal A}(1-y_bt)}=0.
\]
By Lemma~\ref{lem:incoming-weight}, each
$|D_\gamma|=m+d$, so $\Delta$ has degree at most
$h\le n+k-d$. If $d=0$, its constant term is zero by the empty-chain
convention. The allowed degrees $p=\max(1,d),\ldots,n+k$
force all remaining coefficients to vanish successively, since each factor
$a_nH_{k+1-p}/\prod_{b\in\mathcal A}(1-y_bt)$ has constant term $1$.
\end{proof}

The constant term of \eqref{eq:incoming-record-balance} is the ordinary
count $\#\Gamma_k^\uparrow(u,w)=N^{C,k}_{u,d}(w)$.
The positive-degree coefficients encode cancellation among the actual
records, which neither the twisted coproduct nor the cone class
identifies directly. In particular, the arbitrary choice of $J$ in
Corollary~\ref{cor:k-interval-positive} need not produce the chain records.
For the earlier rank-three example, $\mathcal A=\{-3,-2,-1,1,2\}$,
and the two records give $(1+y_1t)+(1-y_1t)=2$.

\section{\texorpdfstring{Factorial $Q/P$ tops for negative-block permutations}
{Factorial Q/P tops for negative-block permutations}}
\label{sec:negative-block-tops}

We now consider a family of type B/C signed permutations that provides
useful factorial-function tops for divided-difference calculations. Let
$A=\{a_1<\cdots<a_q\}\subseteq\{1,\ldots,n\}$, and let
$b_1<\cdots<b_{n-q}$ be its positive complement. Set
\[
 u_A=[-a_1,\ldots,-a_q,b_1,\ldots,b_{n-q}],\qquad
 L_h=a_h+h-1,\qquad
 \lambda=(L_q,L_{q-1},\ldots,L_1).
\]
The entries of $\lambda$ are strictly decreasing. In this section we display the two common alphabets separately:
$\xi$ is the Schur $Q$-function alphabet and
$\eta=(\eta_1,\eta_2,\ldots)$ the primary flag alphabet of
Section~\ref{sec:ordinary-data}. In particular, $\eta$ is not the
reversed Borel alphabet $X$. The factorial parameters are $z$,
independent of both $\xi$ and $\eta$.

For $q>0$, form a list $T$ as follows. Start with
$z_1,\ldots,z_{a_1-1}$, and, for $h=1,\ldots,q-1$, append
\[
 z_{a_h},z_{a_h+1},\ldots,z_{a_{h+1}-1},\ -\eta_h.
\]
An empty initial list is allowed. Its first $L_h-1$ entries consist of
$z_1,\ldots,z_{a_h-1}$ and $-\eta_1,\ldots,-\eta_{h-1}$. In the standard
three-alphabet convention for type C double Schubert polynomials,
\begin{equation}\label{eq:negative-block-q-top}
 \C_{u_A}(\xi;\eta\mid z)=Q_\lambda(\xi\mid T).
\end{equation}
For type B, in the normalization of
\cite{ikeda2011double},
\begin{equation}\label{eq:negative-block-p-top}
 \B_{u_A}(\xi;\eta\mid z)=P_\lambda(\xi\mid 0,T).
\end{equation}
For $A=\varnothing$, both sides are interpreted as $1$.

\begin{proposition}[Factorial-column expansion]\label{prop:negative-block-columns}
Assume $q>0$.
For $1\le h\le q$ and $0\le p\le h-1$, define
\begin{equation}\label{eq:negative-block-D}
 D_{h,L_h-p}
 =
 \sum_{1\le i_1<\cdots<i_p\le h-1}
 \prod_{s=1}^{p}\bigl(\eta_{i_s}+z_{a_h+i_s-s}\bigr).
\end{equation}
The empty product gives $D_{h,L_h}=1$; set $D_{h,m}=0$ for every
other integer $m$. Then
\begin{equation}\label{eq:negative-block-q-columns}
 \C_{u_A}(\xi;\eta\mid z)
 =
 \sum_{1\le m_1<\cdots<m_q\le L_q}
 \det\!\bigl[D_{h,m_j}\bigr]_{h,j=1}^{q}
 Q_{(m_q,\ldots,m_1)}(\xi\mid z).
\end{equation}
The corresponding type B formula is
\begin{equation}\label{eq:negative-block-p-columns}
 \B_{u_A}(\xi;\eta\mid z)
 =
 \sum_{1\le m_1<\cdots<m_q\le L_q}
 \det\!\bigl[D_{h,m_j}\bigr]_{h,j=1}^{q}
 P_{(m_q,\ldots,m_1)}(\xi\mid 0,z).
\end{equation}
\end{proposition}
\begin{proof}
The triple associated to $u_A$ in the vexillary signed-permutation
construction of Anderson--Fulton \cite{andersonfulton2020vexillary} is
\[
 (k_i,p_i,q_i)=(i,q+1-i,a_{q+1-i}),\qquad 1\le i\le q.
\]
Consequently its strict partition has parts $L_q,\ldots,L_1$ and its
flags are $q-1,\ldots,0$. The flagged factorial $Q$-Pfaffian formula
\cite[Theorem~5.1]{matsumura2023tableau}, with that paper's parameters
$b$ replaced by $-z$, assigns to the part $L_h$ the series
\[
 \mathcal Q(t)\prod_{j=1}^{a_h-1}(1-z_jt)
              \prod_{i=1}^{h-1}(1+\eta_it)
 =\mathcal Q(t)\prod_{j=1}^{L_h-1}(1-T_jt),
 \qquad \mathcal Q(t)=\sum_{j\ge0}Q_j(\xi)t^j.
\]
The equality follows from the prefix property of $T$.
The multi-Schur Pfaffian identity
\cite[Proposition~11.1]{ikeda2011double}, appending a zero part when
the length is odd, therefore identifies the
flagged Pfaffian with $Q_\lambda(\xi\mid T)$, proving
\eqref{eq:negative-block-q-top}. Since $s(u_A)=q=\ell(\lambda)$,
type B normalization gives
$2^{-q}Q_\lambda(\xi\mid T)=P_\lambda(\xi\mid 0,T)$ and proves
\eqref{eq:negative-block-p-top}.

For the determinant expansion, write
\[
 N_m(s)=s\prod_{j=1}^{m-1}(s-z_j).
\]
The row polynomial in the symmetrization formula for the flagged
Pfaffian is
\[
 N_{a_h}(s)\prod_{i=1}^{h-1}(s+\eta_i).
\]
The Newton-basis identity
\begin{equation}\label{eq:negative-block-newton}
 (s+\eta_i)N_m(s)=N_{m+1}(s)+(\eta_i+z_m)N_m(s)
\end{equation}
shows, by induction on the number of factors, that the coefficient of
$N_{L_h-p}(s)$ in this row polynomial is exactly
$D_{h,L_h-p}$. Multilinearity of the symmetrization and antisymmetry in
the selected Newton-basis indices give the determinant in
\eqref{eq:negative-block-q-columns}; repeated indices cancel, leaving
strict partitions $(m_q,\ldots,m_1)$. The type B formula follows from
the same normalization applied to each strict partition of length $q$.
\end{proof}

\begin{example}[Interleaving the parameters]
For $A=\{1,2\}$, we have $u_A=[-1,-2]$, $\lambda=(3,1)$, and
$T=(z_1,-\eta_1)$. Proposition~\ref{prop:negative-block-columns} gives
\[
 \C_{[-1,-2]}(\xi;\eta\mid z)
 =Q_{(3,1)}(\xi\mid z)
  +(\eta_1+z_2)Q_{(2,1)}(\xi\mid z).
\]
In type B, replace the two factorial $Q$-functions by
$P_{(3,1)}(\xi\mid 0,z)$ and $P_{(2,1)}(\xi\mid 0,z)$.
For $A=\{1,2,3\}$ the same construction gives
$\lambda=(5,3,1)$, $T=(z_1,-\eta_1,z_2,-\eta_2)$, and the matrix
of coefficients $D_{h,m}$, with columns $m=1,\ldots,5$, is
\[
 \begin{pmatrix}
 1&0&0&0&0\\
 0&\eta_1+z_2&1&0&0\\
 0&0&(\eta_1+z_3)(\eta_2+z_3)&
            \eta_1+\eta_2+z_3+z_4&1
 \end{pmatrix}.
\]
Its maximal minors give the complete factorial-column expansion of
the rank-three longest class.
\end{example}

\begin{remark}[Use as tops and status of the expansion]
The entries \eqref{eq:negative-block-D} are explicit
factorial-column coefficients, each a sum of products of linear factors
$\eta_i+z_j$.
The determinant expansion is generally signed; it is not a claim that
$\C_{u_A}$ or $\B_{u_A}$ is a product of one-column classes, nor is it
a cancellation-free Pieri rule.

The family includes the longest element
$w_0^{(n)}=[-1,-2,\ldots,-n]$, obtained from
$A=\{1,\ldots,n\}$. Every $w\in W_n$ satisfies
\[
 \ell(w_0^{(n)}w^{-1})+\ell(w)=\ell(w_0^{(n)}).
\]
Thus the left divided-difference recursion lowers the top
\eqref{eq:negative-block-q-top} or \eqref{eq:negative-block-p-top} to
any desired class. More generally, a shorter $u_A$ can be used whenever
$\ell(u_Aw^{-1})+\ell(w)=\ell(u_A)$. On a mixed-basis summand the
divided difference obeys the twisted Leibniz rule
\[
 \delta_i\bigl(g\,Q_\mu(\xi\mid z)\bigr)
 =(\delta_i g)Q_\mu(\xi\mid z)+(s_i g)\delta_iQ_\mu(\xi\mid z),
\]
so the coefficient and factorial-Schur parts can be tracked separately.
This descent uses the established divided-difference rules; it does not
rely on the general incoming-letter rule of
Section~\ref{sec:incoming-letters}.
\end{remark}

\section{The spinor row in type D}\label{sec:type-d}

Throughout this section we use the type D length and Bruhat order on
$W_D$. We take the spinor node $\hat 1$ of
\cite{ikeda2011double}: the row of size $p\geq1$ is indexed by
$v'_p=[-(p+1),-1,2,\ldots,p,p+2,\ldots]$. Its polynomial is
$P_{(p)}(\xi\mid z)$, not the type B polynomial $P_{(p)}(\xi\mid 0,z)$.
The special factor depends only on the symmetric-function part of $x$.
The index $v'_p$ is also the fork row $c_{0,p}$ of
Section~\ref{sec:d-triple-columns}.
Write $D_{u,p}^{w,D}$ for the coefficient of $\mathfrak D_w(x;y)$ in
$\mathfrak D_u(x;y)\mathfrak D_{v'_p}(x;z)$. Put
\[
 S(v)=\{|v(i)|:i>0,\ v(i)<0\},\qquad
 R_I(t)=\prod_{i\in I}\frac{1+y_it}{1-y_it},\qquad
 Z_p(t)=\prod_{j=1}^{p}(1-z_jt).
\]
If $u\le w$, take the following sets over the \emph{whole} Bruhat interval:
\[
 I=\bigcap_{u\le v\le w}S(v),\qquad
 J=\biggl(\bigcup_{u\le v\le w} S(v)\biggr)\setminus I.
\]
Thus $I$ consists of indices always negative, and $J$ of indices occurring
with both signs. We use the same paired-weight cone calculation as in
Theorem~\ref{thm:equivariant-incidence}, but with the type D row normalization.

\begin{theorem}[Type D interval formula]\label{thm:d-interval}
On the diagonal,
\begin{equation}\label{eq:d-diag}
 D_{u,p}^{u,D}=\tfrac12[t^p]\bigl(R_{S(u)}(t)-1\bigr)Z_p(t).
\end{equation}
Off the diagonal the coefficient vanishes unless $u<w$ and
$1\le d=\ell_D(w)-\ell_D(u)\le p$. In that range let $N$ be the
\emph{ordinary type D} coefficient of $\mathfrak D_w$ in
$\mathfrak D_u\mathfrak D_{v'_d}$. Then
\begin{equation}\label{eq:d-off}
 D_{u,p}^{w,D}
 = N[t^{p-d}]\, \frac{R_I(t)Z_p(t)}{\prod_{i\in J}(1-y_it)} .
\end{equation}
The coefficient is nonzero for independent alphabets exactly when $N>0$.
In that case $r=|J|-d-1\ge0$ and $2^r$ divides $N$.
\end{theorem}

\begin{proof}
Work in rank $n$ sufficiently large to contain the indices and rows in
question. Let $V$ be the tautological maximal isotropic subbundle, $c_t$
the equivariant total Chern polynomial, and $C(t)=\prod_{i=1}^n(1+y_it)$.
By \cite[Remark~4.4, Theorem~6.6 and (10.2)]{ikeda2011double}, or by
restriction to every fixed point, the row is represented by
\[
 \tfrac12[t^p]Z_p(t)\bigl(C(t)/c_t(V)-1\bigr).
\]
Indeed $C(t)/c_t(V)$ restricts at $v$ to $R_{S(v)}(t)$, and
$P_{(p)}(\xi\mid z)=\sum_{j=0}^{p-1}(-1)^j e_j(z_1,\ldots,z_p)P_{p-j}(\xi)$.
This proves \eqref{eq:d-diag}, including the subtraction of $1$.

Let $R=X^u\cap X_w$ be the intersection of opposite Schubert varieties.
Integration of the row over $R$ extracts the desired coefficient:
in the equivariant pairing, $[X_w]$ is dual to the opposite Schubert
class indexed by $w$ (disjointness or negative degree gives zero for
the other indices). The intersection is empty unless $u\le w$;
otherwise $R$ is irreducible of dimension $d$. When $d>0$, the integral
of $1$ is zero. On the bundle of lines $\mathbb P(V|_R)$ put
$H=c_1^T(\mathcal O(1))$. The projective bundle formula expresses
$\int_R[t^k]1/c_t(V)$ as the integral of $H^{n-1+k}$ on this bundle.
Thus it suffices to push its fundamental cycle to the ambient projective
space by the line-forgetting-the-flag map $q$.

Let $Y$ be the image. Its coordinate span is $\mathbb P(K)$, where $K$
has the one weight $-y_i$ for $i\in I$, both weights $\pm y_i$ for
$i\in J$, and just $y_i$ otherwise. To see this, each coordinate weight
is a vertex of the cross-polytope of weights $\{\pm y_i\}$. If that
coordinate occurs on $Y$, a one-parameter subgroup limit in $Y$ gives
its coordinate line. The projective fiber over this line has a torus
fixed point, hence the line occurs in $V|_v$ for some $v\in [u,w]$.
The converse follows directly from these fixed flags.

If $q$ drops dimension, its cycle pushforward vanishes equivariantly and
ordinarily. Otherwise it is $e[Y]$, where $e$ is the generic degree.
Write $m=|J|$ and $h=\operatorname{codim}_{\mathbb P(K)}Y=m-d$.
The paired-weight cone argument in the proof of
Theorem~\ref{thm:equivariant-incidence} applies without change and gives
\begin{equation}\label{eq:d-cone}
 [Y]_T=b(2H)^h\qquad\text{for an integer }b>0 .
\end{equation}
In particular, no complete-intersection assumption on $Y$ is needed.
Moreover $m\ge d>0$, and orthogonal isotropy gives the nontrivial
equation $\sum_{i\in J}X_iX_{-i}=0$ in paired coordinates normalized for
the quadratic form. Thus $h\ge1$.

Applying the projective bundle formula now on $\mathbb P(K)$ gives
\[
 \int_R [t^k]1/c_t(V)
    =e b\,2^h [t^{k-d}]1/c_t(K).
\]
Taking $p=d$ and forgetting equivariance identifies $e b\,2^{h-1}=N$.
In the dimension-dropping case $N=0$ instead. Finally,
$C(t)/c_t(K)=R_I(t)/\prod_{i\in J}(1-y_i t)$, proving
\eqref{eq:d-off} and the divisibility. For $p\ge d$ the coefficient of
$z_1\cdots z_{p-d}$ is $(-1)^{p-d}N$, proving exact support.
\end{proof}

\subsection{Positive weights without a zero parameter}
Here is a finite sum for each coefficient in Theorem~\ref{thm:d-interval}.
For disjoint ordered lists $L,B$ of indices write $y_L=(y_i:i\in L)$,
and set, using concatenation and \eqref{eq:explicit-weight},
\[
 A_k(L,B)= W_k\bigl((y_L,y_B);(y_B,-z_1,\ldots,-z_p)\bigr),
 \qquad |L|+k-1=p .
\]
Set $A_k=0$ if $k<0$. When $L$ is nonempty, every factor here is either
$y_i-z_j$ or $y_i+y_j$ with \emph{distinct} indices: if the stay node is the
$a$th member of $B$, the constant used has position at least $|L|+a>a$.

\begin{corollary}[Triple positivity for the spinor row]\label{cor:d-spinor-positive}
For every $u,w\in W_D$ and $p\ge1$,
\[
 D_{u,p}^{w,D}(y;z)\in
 \mathbb Z_{\ge0}[y_a+y_b:1\le a<b][y_i-z_j:i,j\ge1].
\]
\end{corollary}
\begin{proof}
On the diagonal list $S(u)=(f_1,\ldots,f_{2s})$ in increasing order.
The even sign condition is essential. The formula is
\begin{equation}\label{eq:d-pair}
 D_{u,p}^{u,D}
 =\sum_{q=1}^s (y_{f_{2q-1}}+y_{f_{2q}})
 A_{p-1}\bigl((f_{2q-1},f_{2q}),(f_1,\ldots,f_{2q-2})\bigr).
\end{equation}
Indeed $R_{\{a,b\}}-1=2(y_a+y_b)t/((1-y_at)(1-y_bt))$.
Telescope $R_{S(u)}-1$ one \emph{pair} at a time in \eqref{eq:d-diag};
the finite path sum \eqref{eq:explicit-weight} gives \eqref{eq:d-pair}.
For instance $u=[-2,-1]$, $p=2$ gives
$(y_1+y_2)((y_1-z_1)+(y_2-z_2))$.

Off the diagonal with $N>0$ and $d\le p$, start with the increasing
list $L=J$, $k=p-d$, and scalar $N/2^r$. Make $r$ successive choices.
If $a,b$ are the first and last members of the current list $L$, the
three choices are:
\[
 \begin{array}{c|c|c}
 \text{new list}&\text{new index}&\text{weight}\\ \hline
 L\setminus\{a\} & k   &1\\
 L\setminus\{b\} & k   &1\\
 L               & k-1 &y_a+y_b
 \end{array}
\]
At each leaf multiply the accumulated weight by $A_k(L,I)$, with $I$
in increasing order, and sum over all leaves. This is the coefficient
$D_{u,p}^{w,D}$. In fact each branching uses the identity
\[
 2=(1-y_at)+(1-y_bt)+(y_a+y_b)t
\]
in \eqref{eq:d-off}: the first two terms cancel a denominator and the
third lowers the coefficient index. At a leaf $|L|+k-1=p$ and
$|L|\ge |J|-r=d+1\ge2$; in particular the two pivots are always
distinct. The divided-difference identity in the proof of
Theorem~\ref{thm:triple-pieri} identifies the remaining coefficient with
$A_k(L,I)$. This proves positivity over the integers with no bare $y_i$,
even when the ordinary multiplicity exceeds one.
\end{proof}

\begin{example}[A nontrivial pair branching]\label{ex:d-spinor-branching}
Take $u=[-1,2,-3,4]$, $w=[-2,1,-4,3]$ and $p=3$. Here $d=2$, $N=2$,
$I=\varnothing$, $J=\{1,2,3,4\}$, and there is one branching. Its three
leaves give
\[
 \begin{split}
 D_{u,3}^{w,D}={}&
 (y_2-z_1)+(y_3-z_2)+(y_4-z_3)\\
 &+(y_1-z_1)+(y_2-z_2)+(y_3-z_3)+(y_1+y_4).
 \end{split}
\]
In particular, simply deleting the zero slots from the B/C path formula
is not the type D rule.
\end{example}

\begin{remark}[Interval data versus endpoint data]
In contrast to the type B/C maximal-isotropic formula,
\eqref{eq:d-off} uses the full Bruhat interval. An endpoint-only
refinement would require proving $I=F(u,w)$ and $J=M(u,w)$ on the
ordinary support. The stronger equality $N=2^r$, rather than only
$2^r\mid N$, is another question. Neither refinement is assumed in
Theorem~\ref{thm:d-interval} or in its positivity proof.
\end{remark}

\section{Positive triple Pieri for type D rows}\label{sec:d-triple-columns}

The natural incoming-letter scan fails in type D
(Remark~\ref{rem:factorization-type-d}). We replace it by marked
deletions in a reduced word adapted to a right parabolic subgroup.
First we compute multiplication by an elementary polynomial in Borel
roots. Identifying the stable factorial lifts is a separate step:
the bare elementary polynomial is not, in general, the desired
independent-parameter Schubert class.

\subsection{Marked deletions for elementary multiplication}\label{sec:d-columns}

Let $1\le m\le n$. The multiplier is $e_p(X_1,\ldots,X_m)$,
$1\le p\le m$, on the \emph{complete} flag variety. In signed-permutation
coordinates the relevant positions are
$I=\{n-m+1,\ldots,n\}$, by \eqref{eq:borel-convention}.
Write $\sigma_v$ for the type D equivariant Schubert class.

To find the coefficient at $w$, sort the entries of $w$ in the positions
$I$ in increasing signed integer order, leaving all other positions
unchanged. Call the result $v$ and write $w=vh$. This is the length-additive
right parabolic decomposition for the subgroup $\mathfrak S_I$ permuting
those positions. Concatenate any reduced words for the two factors:
\[
 w=s_{i_1}\cdots s_{i_M}\,\big|\,s_{i_{M+1}}\cdots s_{i_L}.
\]
Use $\alpha_0=-y_1-y_2$ for the fork $s_0=[-2,-1]$ and
$\alpha_i=y_i-y_{i+1}$ for $i>0$. At position $j$ record the two
coordinate indices $B_j=\supp(\beta_j)$ of the root
\[
 b_j=s_{i_{j+1}}\cdots s_{i_L},\qquad \beta_j=b_j^{-1}\alpha_{i_j}.
\]
These roots use the \emph{full} suffix, even if some of its letters
will be deleted.

\begin{theorem}[Marked-subword elementary Pieri rule in type D]\label{thm:d-column-pieri}
Delete letters only to the left of the bar, so that the retained word is
a reduced word for $u$. For each such deletion set $J$, start with $A=I$
and process its positions $j$ from right to left. At position $j$ mark
one index in $A\cap B_j$, then remove \emph{all} of $A\cap B_j$ from $A$.
If there is no index to mark, discard this choice of $J$. Denote the
remaining set by $A_J$. With $d=\ell_D(w)-\ell_D(u)$, one has
\begin{equation}\label{eq:d-column-pieri}
 [\sigma_w]\bigl(e_p(X_1,\ldots,X_m)\sigma_u\bigr)
  =\sum_{\text{marked deletions}}
       e_{p-d}\bigl(-y_{w(a)}:a\in A_J\bigr).
\end{equation}
Here $e_0=1$, and $e_j$ is zero for $j<0$ or $j>|A_J|$.
In ordinary cohomology only $d=p$ contributes, and the coefficient
is exactly the number of marked deletions. The marks are distinct flag
positions after reversing $a\mapsto n+1-a$.
\end{theorem}

\begin{proof}
Put $P_A=\prod_{a\in A}(1-y_a t)$ and
$E(t)=\prod_{a=1}^m(1+X_a t)$. At a fixed point $x$ one has
$E(t)|_x=x(P_I)$. Work in the type D nil-Hecke ring with
$\partial_i=(1-s_i)/\alpha_i$. By Schubert/nil-Hecke duality the desired
generating polynomial is
\[
 [\sigma_w](E(t)\sigma_u)=\sigma_u(\partial_w P_I).
\]
Indeed, on a group element $x$ the functional on the right takes the
value $\sigma_u(xP_I)=x(P_I)\sigma_u(x)$; extend linearly in the
localized group basis and evaluate at $\partial_w$. Here
$\sigma_u(\partial_a)=\delta_{u,a}$, and $P_I$ is on the \emph{right}
of $\partial_w$.

Read the reduced word from right to left, using
$\partial_i f=s_i(f)\partial_i+(f-s_i(f))/\alpha_i$.
The first term retains a letter; the second deletes it. After processing
the suffix $b_j$ the polynomial factor on each branch, apart from its
scalar multiplicity and power of $t$, is $b_j(P_A)$ for its live set $A$.
In the $h$-part we still have $A=I$: every generator there fixes $P_I$,
so no deletion is possible. In the $v$-part the transported root
$\beta=\beta_j$ is positive and is not a difference of two indices in
$I$. Indeed the suffix roots of a reduced word enumerate without repetition
the positive roots sent negative by that word. Those in the $h$-part
already exhaust the inversions of $w$ internal to $\mathfrak S_I$,
since $v$ takes every positive root of this subsystem to a positive root.

For any remaining $\beta$ let $H=A\cap\supp(\beta)$. We claim
\begin{equation}\label{eq:d-column-deletion}
 \frac{P_A-s_\beta(P_A)}{\beta}=|H|\,t\,P_{A\setminus H}.
\end{equation}
The positive roots in our convention are $y_a-y_b$ and $-y_a-y_b$
for $a<b$. For a difference root, if it meets $A$, it can only meet
it at $b$, since $I$ is a final segment and an internal difference has
been excluded. Replacing $1-y_b t$ by $1-y_a t$ gives the claim.
For $\beta=-y_a-y_b$ the reflection interchanges $y_a$ with $-y_b$.
A single live index gives $t$ after division; for two live indices
the quadratic terms cancel:
\[
 (1-y_at)(1-y_bt)-(1+y_bt)(1+y_at)=2t(-y_a-y_b).
\]
If neither index is live the difference is zero. This proves
\eqref{eq:d-column-deletion}, including the multiplicity two at a
signed exchange.

Transporting this identity by $b_j$ gives the deletion term at the
current simple reflection. Its surviving factor is
$b_j(P_{A\setminus H})=s_{i_j}b_j(P_{A\setminus H})$, because all
coordinates moved by $s_\beta$ have been removed from the live set.
On retention the new factor is $s_{i_j}b_j(P_A)$. Thus on \emph{both}
branches the full suffix advances by the same reflection, proving the
assertion about the live set by induction. The retained nil-Hecke word
is zero if it is not reduced; otherwise pairing with $\sigma_u$ selects
exactly the retained words for $u$. Each has $d$ deletions and contributes
$t^d w(P_{A_J})$ once per marking. Taking $[t^p]$ proves the formula.
\end{proof}

\begin{example}[Recovering the coefficient missed by the scan]\label{ex:d-deletions}
For the failed scan in Remark~\ref{rem:factorization-type-d} we have
$m=p=2$, $I=\{2,3\}$, $u=[3,2,1]$, and
$w=[1,-3,-2]=s_0s_1s_2s_0s_1$ with $h=\id$. The only contributing
deletions are positions $4$ and $1$, in that order. Their supports are
$\{1,2\}$ and $\{1,3\}$, so their marks are forced to be $2$ and $3$;
the retained word is $s_1s_2s_1$. This gives the ordinary coefficient
$1$. At $m=1$ the only possible degree is $p=1$: the diagonal weight
is $X_1|_u$, and a cover contributes $1$ precisely when its deleted
root meets the single live position. This is the divisor rule.
\end{example}

\subsection{Factorial lifts}
Write $r$ for the node in signed-permutation coordinates, so that away
from the fork $m=n-r$ counts flag positions as in
Theorem~\ref{thm:d-column-pieri}.
The following indices specify the right factors unambiguously:
\[
 c_{r,p}=s_{r+p-1}\cdots s_r\quad(r\ge1),\qquad
 c_{0,p}=s_p\cdots s_2s_0 .
\]
At $p=1$ these mean $s_r$ and $s_0$, respectively. Take $n$ large
enough to contain $u,w,c_{r,p}$. We first identify the independent-parameter
lift; factorializing the bare $e_p(X_1,\ldots,X_k)$ without this step
need not even give the right divisor.

\begin{lemma}[Factorial lifts of the rows]\label{lem:d-factorial-columns}
Put $C_-(t)=\prod_{i=1}^n(1-y_it)$ and
$Z_m(t)=\prod_{j=1}^m(1-z_jt)$. For $r\ge2$ the right factor
$\mathfrak D_{c_{r,p}}(x;z)$ in the finite flag ring with left parameters
$y$ is
\begin{equation}\label{eq:d-factorial-columns}
 [t^p]\frac{Z_{r+p-1}(t)}{C_-(t)}
           \prod_{a=1}^{n-r}(1+X_at).
\end{equation}
At the forks use the signed lists $I_0=(1,\ldots,n)$ and
$I_1=(-1,2,\ldots,n)$. At a fixed point $v$ the two lifts are
\begin{equation}\label{eq:d-fork-lifts}
 \tfrac12[t^p]Z_p(t)
 \left(\frac{\prod_{a\in I_r}(1-y_{v(a)}t)}{C_-(t)}
                  +\epsilon_r\right),\qquad
 \epsilon_0=-1,\quad\epsilon_1=1 .
\end{equation}
Thus the sum of the two fork classes has lift
\eqref{eq:d-factorial-columns} with $r=1$; in particular, its ordinary
specialization is $e_p(X_1,\ldots,X_{n-1})$. At $r=0$ the ordinary
full elementary class is twice the spinor class.
\end{lemma}
\begin{proof}
For $r\ge1$ the indicated descending word is its index's unique reduced
word: it has neither an available commutation nor a braid. In the IMN
splitting into a left type A factor, a type D Stanley factor, and a
right type A factor \cite[Section~8]{ikeda2011double}, every splitting
therefore cuts this word into three consecutive blocks. The primary
variables $\eta_i$ restrict to $y_{v(i)}$; write $Q(t)$ for the single
Schur $Q$-series, which restricts to $R_{S(v)}(t)$.
If the left block has length $i$, its inverse type A polynomial at $-z$
is $(-1)^i e_i(z_1,\ldots,z_{r+p-1})$. A right block of length $j$
has type A polynomial $h_j(\eta_1,\ldots,\eta_r)$.

For clarity, a nonempty descending middle block of length $b$ with
letters at least $2$ has Stanley function $Q_b$. In each type D
nilCoxeter factor with variable $x$, the letters occur in the order
$\cdots,3,2,1,0,2,3,\ldots$. A nonempty consecutive descending segment
of letters at least $2$ can be read in exactly two ways: only its last
letter can be taken from the ascending arm. The product over the
variables thus gives $[t^b]\prod_x(1+xt)/(1-xt)=Q_b$. If the middle
block ends in $1$, the final nonempty segment has just one choice and
the result is $Q_b/2=P_b$. The empty block contributes $1$.

For $r\ge2$, summing the three block lengths gives the coefficient of
$t^p$ in $Z_{r+p-1}(t)Q(t)/\prod_{a=1}^r(1-\eta_at)$.
At $v$, canceling the factors for its negative entries gives
\[
 \frac{R_{S(v)}(t)}{\prod_{a=1}^r(1-y_{v(a)}t)}
   =\frac{\prod_{a=r+1}^n(1-y_{v(a)}t)}{C_-(t)}.
\]
This proves \eqref{eq:d-factorial-columns} by fixed-point injectivity.
For $r=1$ the only change is the factor $1/2$ for a nonempty middle
block when the right block is empty. Subtract
$[t^p]Z_p(t)(Q(t)-1)/2$ from the preceding expression. The subtracted
class is precisely the spinor factor $c_{0,p}$ of
Theorem~\ref{thm:d-interval}. Using
$2/(1-at)-1=(1+at)/(1-at)$ gives \eqref{eq:d-fork-lifts} for $r=1$,
and the spinor formula itself gives it for $r=0$.
\end{proof}

\begin{example}[The fork diagonals at the identity]\label{ex:fork-diagonals}
The two fork lifts are already different at the identity:
\[
 c_{\id,c_{0,p}}^{\id,\mathfrak D}(y;z)=0,\qquad
 c_{\id,c_{1,p}}^{\id,\mathfrak D}(y;z)
       =\prod_{j=1}^p(y_1-z_j).
\]
For the second identity, the reversed sign in $I_1$ gives
$(R_{\{1\}}+1)/2=(1-y_1t)^{-1}$.
Both coefficients vanish at $z=y$, as required for nonidentity
Schubert classes. The additive constants in \eqref{eq:d-fork-lifts}
are therefore essential.
\end{example}

\subsection{Triple deletion weights and positivity}
Fix $u,w\in W_D$ and a row $c_{r,p}$. For $r\ge2$ take
$I=\{r+1,\ldots,n\}$ and $M=r+p-1$; at either fork take
$I=\{1,\ldots,n\}$ and $M=p$. Use $(u',w')=(u,w)$ except at $r=1$,
where $(u',w')=(\tau u\tau,\tau w\tau)$ with $\tau=[-1,2,\ldots,n]$.

Fix an adapted reduced word for $w'$ as in Theorem~\ref{thm:d-column-pieri}.
Let $\operatorname{Del}_r(u,w)$ be the collection of sets $J$ of positions
left of its bar whose deletion leaves a reduced word for $u'$ and for
which each deletion, read from right to left starting with $I$, meets at
least one live index. Each $J$ occurs once, regardless of its number of
markings. For $J\in\operatorname{Del}_r(u,w)$, let $A_J$ be its remaining
live indices and put $S_J=w(A_J)$, except that $S_J=w(\tau(A_J))$ at $r=1$.

Let $h$ count the deletions in $J$ that remove two live indices, and set
\[
 B=\{|b|:b\in S_J,\ b<0\},\qquad
 L=\{1,\ldots,n\}\setminus\{|b|:b\in S_J\}.
\]
Write $d=\ell_D(w)-\ell_D(u)$, $q=p-d$, and
$R_B(t)=\prod_{i\in B}(1+y_it)/(1-y_it)$. Define the weight
\[
 \wt_{r,p}(J)=2^h[t^q]\frac{R_B(t)Z_M(t)}{\prod_{i\in L}(1-y_it)},
\]
with $[t^q]=0$ for $q<0$.

\begin{theorem}[Triple row Pieri formula in type D]\label{thm:d-triple-columns}
For $u,w\in W_D$ and each row $c_{r,p}$, the triple Pieri coefficient is
\begin{equation}\label{eq:d-triple-deletion}
 c_{u,c_{r,p}}^{w,\mathfrak D}(y;z)=
 \begin{cases}
 \displaystyle\sum_{J\in\operatorname{Del}_r(u,w)}\wt_{r,p}(J), & r\ge2,\\[6pt]
 \displaystyle\frac12\left(\sum_{J\in\operatorname{Del}_r(u,w)}\wt_{r,p}(J)+
       \delta_{u,w}\epsilon_r[t^p]Z_p(t)\right), & r=0,1,
 \end{cases}
\end{equation}
where $\epsilon_0=-1$ and $\epsilon_1=1$.
\end{theorem}
\begin{proof}
In \eqref{eq:d-factorial-columns} the ratio multiplying the elementary
series is a left scalar. Apply Theorem~\ref{thm:d-column-pieri} to the
series and group the $2^h$ markings of each deletion set. Positive
output letters cancel their denominator factors in $C_-(t)$ and negative
letters give $R_B(t)$. This proves the first case of \eqref{eq:d-triple-deletion}.
For the fork formulas use \eqref{eq:d-fork-lifts} instead. The coordinate
change $\tau$ interchanges $\alpha_0,\alpha_1$ and fixes the other
simple roots, hence conjugates the divided differences and permutes
their dual Schubert basis. Applying the full-position deletion calculation
in these coordinates to the numerator and then undoing $\tau$ gives
exactly the signed output above. The scalar $Z_p/C_-$ was never
conjugated. The additive scalar in \eqref{eq:d-fork-lifts} contributes
only on the diagonal. Finite-rank extraction gives the stable coefficient:
IMN restrictions stabilize, and the triangular extraction at $w$ uses
only indices below $w$, all in the finite parabolic containing $w$.
\end{proof}

\begin{corollary}[Positivity for type D triple row coefficients]\label{cor:d-triple-column-positivity}
For all $u,w\in W_D$ and every row $c_{r,p}$, including each of the
two fork rows, one has
\[
 c_{u,c_{r,p}}^{w,\mathfrak D}(y;z)\in
 \mathbb Z_{\ge0}[y_a+y_b:1\le a<b][y_i-z_j:i,j\ge1].
\]
\end{corollary}
\begin{proof}
Fix $J\in\operatorname{Del}_r(u,w)$ in \eqref{eq:d-triple-deletion}.
Away from the forks, $|L|=r+d+h$: each deletion removes one index, and a double
deletion removes one more. Apply the three-way branching identity
\[
 2=(1-y_at)+(1-y_bt)+(y_a+y_b)t
\]
from the spinor formula $h$ times, always choosing the first and last
indices $a,b$ of the current list $L$. The first two branches remove $a$
or $b$ from the denominator; the third retains the list, lowers $q$ by
one, and contributes $y_a+y_b$. At a leaf $|L|+q-1=M$ and
$|L|\ge r+d\ge2$. For the forks off the diagonal, the first deletion
processed removes two live indices: all are live initially and the
adapted word excludes the internal difference roots. Thus $h\ge1$ and
$|L|=d+h$. Make $h-1$ branchings instead; again $|L|+q-1=M$ at a leaf
and $|L|\ge d+1\ge2$. This uses the fork normalization integrally.

At any leaf with $q\ge0$, use the path formula \eqref{eq:explicit-weight}
with nodes $(y_L,y_B)$ and constants $(y_B,-z_1,\ldots,-z_M)$, ordering
$B$ the same way in both lists. A stay uses a constant in a position at
least the current node position. At the $i$th node of $B$ this is at
least $|L|+i>i$, so a stay cannot give $2y_b$. Consequently every factor
is a mixed difference or a sum of \emph{distinct} $y$'s.

On the fork diagonals $L$ is empty and the combined expression is
$[t^p]Z_p(R_B+\epsilon_r)/2$. For $r=0$, $|B|$ is even and
\eqref{eq:d-pair} applies. For $r=1$, $|B|$ is odd because the input
list has one sign reversed. Set aside $a\in B$; start the telescoping
sum at $(R_{\{a\}}+1)/2=(1-y_at)^{-1}$. Its contribution is
$\prod_{j=1}^p(y_a-z_j)$. Adjoin the remaining indices in disjoint
pairs, using the same pair increment and positive paths as in
\eqref{eq:d-pair}. This proves the claimed semiring membership also
for the individual fork coefficients.
\end{proof}

\begin{example}
Let $r=p=2$, $u=[3,4,1,2]$, and $w=s_0u=[3,4,-2,-1]$. Choose the
adapted word starting with $s_0$ followed by a reduced word for $u$
(the last two entries of $w$ are already sorted, so its right
parabolic factor is the identity). The cover has a unique deletion by
strong exchange; its root is $-y_3-y_4$, so both positions are removed.
Thus $B=\varnothing$, $L=\{1,2,3,4\}$, $q=h=1$. The two cancellation
branches and the pair branch give, respectively,
\[
 \begin{split}
 &(y_2-z_1)+(y_3-z_2)+(y_4-z_3),\\
 &(y_1-z_1)+(y_2-z_2)+(y_3-z_3),\qquad y_1+y_4 .
 \end{split}
\]
Their sum is the coefficient for the right factor $c_{2,2}=s_3s_2$.
\end{example}

\bibliographystyle{acm}
\bibliography{formschub}
\end{document}